\documentclass[pdflatex,sn-mathphys-num]{sn-jnl}

\usepackage{graphicx}%
\usepackage{multirow}%
\usepackage{amsmath,amssymb,amsfonts}%
\usepackage{amsthm}%
\usepackage{bm}
\usepackage{mathrsfs}%
\usepackage[title]{appendix}%
\usepackage{xcolor}%
\usepackage{textcomp}%
\usepackage{manyfoot}%
\usepackage{booktabs}%
\usepackage{algorithm}%
\usepackage{array}%
\usepackage{algorithmicx}%
\usepackage{algpseudocode}%
\usepackage{listings}%
\usepackage{todonotes}
\usepackage{placeins}
\usepackage{tikz}
\usetikzlibrary{
    positioning,
    shapes.geometric,
    arrows.meta
}
\usetikzlibrary{positioning,shapes.geometric,arrows.meta,fit,calc}
\usepackage{subfig}
\usepackage{ulem}

\theoremstyle{thmstyleone}%
\theoremstyle{thmstyletwo}%

\theoremstyle{thmstylethree}%

\begin{document}

\title[Semi-Implicit Co-Simulation of Mltibody and Finite Element Systems with History-Dependent Material Models]{Semi-Implicit Co-Simulation of Multibody and Finite Element Systems with History-Dependent Material Models}


\author*[]{\fnm{Mascha} \sur{Niemeyer}}\email{mascha.niemeyer@ovgu.de}

\author[]{\fnm{Laurenz} \sur{Stellmach}}\email{laurenz.stellmach@ovgu.de}

\author[]{\fnm{Elmar} \sur{Woschke}}\email{elmar.woschke@ovgu.de}

\author[]{\fnm{Daniel} \sur{Juhre}}\email{daniel.juhre@ovgu.de}

\affil[]{\orgname{Otto von Guericke University Magdeburg}, \orgdiv{Institute of Materials, Technologies and Mechanics},   \orgaddress{\street{Universitaetsplatz 2}, \postcode{39104} \city{Magdeburg},  \country{Germany}}}


\abstract{The coupling of multibody system (MBS) simulations with spatially resolved finite-element (FE) models allows complex constitutive behavior to be considered at system level. However, repeated evaluations of the FE subsystem can dominate the computational effort of an implicit coupling. Existing Jacobian-based semi-implicit approaches reduce this effort by locally approximating the subsystem reaction forces with respect to the coupling kinematics. For history-dependent material models, this approximation becomes insufficient because both the reaction forces and the internal material state may evolve even at constant coupling kinematics. The present work extends the semi-implicit coupling approach to FE subsystems with evolving internal variables. A temporal contribution is introduced into the local force approximation, while the internal variables are propagated using temporal and kinematic sensitivities. A separate history-related error indicator supplements the existing force-related criterion to control the update of the local approximation. The required derivatives are obtained through numerical perturbations without requiring access to the constitutive equations or FE matrices, but with access to the internal variables and reproducible subsystem evaluations. The approach is verified using generalized Maxwell models under relaxation, harmonic loading, and free vibration of a dynamically coupled system. Its applicability to nonlinear history-dependent subsystems is demonstrated using a three-dimensional FE model with the Stress-Induced Restructuration Model (SIRM). For harmonic loading of the Maxwell model, the reaction-force amplitudes differ by at most 0.37\,\% from the fully implicit reference solutions. For the nonlinear SIRM model, the number of full FE reference evaluations is reduced by more than 96\,\% compared with the fully implicit coupling, excluding the additional FE evaluations performed in parallel to construct the local approximation.}



\maketitle


\section{Introduction}

\subsection{Motivation and background}
\label{sec:background}

The numerical analysis of complex mechanical systems frequently requires models with substantially different spatial and temporal resolutions. Multibody system (MBS) models are particularly well suited for predicting the global dynamics of mechanical systems over long time intervals and a large number of time steps. Individual components, however, may exhibit strongly nonlinear, rate-dependent, and history-dependent behavior that cannot always be represented adequately by simple force elements. In such cases, detailed finite-element (FE) models provide a means of resolving the local deformation and constitutive response while retaining the system-level description within the MBS formulation. Partitioned simulation and co-simulation approaches enable such heterogeneous models to be combined while preserving the numerical methods and software environments appropriate for the individual subsystems~\cite{Gomes2018,Sicklinger2014}, as, for instance, in the coupled simulation of a multibody pantograph and a finite-element catenary model~\cite{Ambrosio2009}, rotor systems in hydrodynamic bearings~\cite{BuschSchweizer}, and mechatronic systems combining multibody and thermal engine models~\cite{Gonzalez2011}.

Rubber bushings and related elastomeric components constitute a
representative class of components for which such a detailed description may become relevant. Besides transmitting loads and permitting relative motion, they are commonly employed for vibration isolation and energy dissipation. Their mechanical response may depend on deformation amplitude, loading rate, temperature, preload, and previous loading history. Relevant phenomena include nonlinear elasticity, hysteresis, stress softening, relaxation, and permanent set~\cite{Adduci2024,Wohlleben2026}. For system-level simulations, these components are often represented by reduced force elements, tabulated characteristic data, rheological models, or phenomenological component models \cite{Sedlaczek2010,Puel_2013}. Such representations are attractive because of their comparatively low computational cost. Data-driven surrogate models such as dynamic mode decomposition with control or neural ODEs can be evaluated at comparably low cost, but simple formulations of this kind were found to generalize poorly when trained on data with strongly varying excitation frequency and amplitude~\cite{Wohlleben2026}. Classical model order reduction techniques such as component mode synthesis~\cite{CraigBampton1968} provide efficient representations of flexible bodies, but are generally based on linear structural assumptions. Nonlinear model reduction and hyper-reduction techniques can also be applied to subsystems with nonlinear, history-dependent constitutive models. If, however, the local deformation field, multiaxial loading, or the constitutive material response itself has to be resolved directly, a spatially discretized FE representation remains appropriate.

A broad range of constitutive formulations has been developed for rubber-like materials. Hyperelastic models describe the nonlinear elastic response, but additional mechanisms are required to represent dissipative and history-dependent effects. One class is formed by phenomenological material models that reproduce characteristic macroscopic observations without assigning every contribution to a specific microstructural mechanism. An example is the Model of Rubber Phenomenology (MORPH) introduced by Besdo and Ihlemann and subsequently developed for finite-element applications~\cite{Besdo_2003,BesdoHohlIhlemann2005}. Such phenomenological formulations provide a flexible means of describing characteristic inelastic effects of rubber-like materials, including hysteresis, stress softening, and permanent set.

In parallel, physically motivated constitutive approaches have been developed in which the macroscopic response is related more directly to mechanisms of the polymer and filler networks. Depending on the formulation, such models can account for load history, deformation rate, temperature, holding times, and stress softening through the evolution of additional state quantities \cite{Raghunath_2016,Plagge_2017,Plagge_2020}. Although the physical interpretation of these quantities differs between material models, many history-dependent constitutive formulations share the characteristic that their current response is not determined by the instantaneous deformation alone. Instead, additional internal variables are required to describe the current material state.

This property can already be illustrated using a simple linear-viscoelastic model. For a generalized Maxwell model~\cite{SimoHughes1998}, the stress may, for example, be written as
\begin{align}
    \sigma(t)
    &=
    E_{\infty}\varepsilon(t)
    +
    \sum_{i=1}^{N} q_i(t),
    \label{eq:intro_gmm_stress}
    \\
    \dot{q}_i(t)
    +
    \frac{1}{\tau_i}q_i(t)
    &=
    E_i \dot{\varepsilon}(t),
    \qquad i=1,\ldots,N ,
    \label{eq:intro_gmm_internal}
\end{align}
where $E_{\infty}$ denotes the equilibrium modulus, $q_i$ the stress-like internal variable of the $i$th Maxwell branch, and $\tau_i$ the corresponding relaxation time. Consequently, two material states with identical instantaneous strain may exhibit different stresses if they originate from different loading histories. Moreover, the internal variables may continue to evolve while the externally prescribed deformation remains constant.

More generally, a history-dependent constitutive relation may be represented in the abstract form
\begin{align}
    \boldsymbol{\sigma}
    &=
    \widehat{\boldsymbol{\sigma}}
    \left(
        \mathbf{F},
        \mathbf{h},
        t
    \right),
    \label{eq:intro_constitutive_stress}
    \\
    \dot{\mathbf{h}}
    &=
    \mathbf{g}
    \left(
        \mathbf{F},
        \dot{\mathbf{F}},
        \mathbf{h},
        t,
        \ldots
    \right),
    \label{eq:intro_constitutive_internal}
\end{align}
where $\mathbf{F}$ denotes the deformation gradient and $\mathbf{h}$ collects the internal variables describing the material history. The precise structure and physical meaning of $\mathbf{h}$ are model-dependent. For the present work, the essential property is that the state of the constitutive model evolves in time and therefore introduces memory into the FE subsystem.

Embedding such a detailed subsystem into a system-level simulation creates a characteristic computational imbalance. While an MBS model typically contains a comparatively small number of generalized coordinates, its transient simulation may require a large number of time steps and repeated evaluations of the force elements. A nonlinear FE subsystem, in contrast, may contain a large number of degrees of freedom and may require iterative equilibrium and constitutive updates for every evaluation. Consequently, the evaluation of the spatially resolved subsystem can dominate the total computational effort of the coupled simulation. This observation also forms an important motivation for the MBS--FE coupling approach of Busch and Schweizer, who point out that the numerical solution of the FE or PDE subsystem commonly constitutes the most expensive part of the coupled problem~\cite{BuschSchweizer}.

At the same time, the interface between both subsystems is often much smaller than the state space of the detailed model. In a typical force/displacement coupling, the MBS provides a set of kinematic quantities to the FE subsystem, whereas the FE model returns resultant forces and moments rather than its complete spatial force field~\cite{BuschSchweizer}. This low-dimensional coupling interface is an important prerequisite for reducing the cost of the coupled simulation: although the internal FE problem may be large, only a comparatively small set of quantities has to be exchanged between the subsystems.

Different partitioned coupling strategies provide different compromises between computational effort, coupling accuracy, and numerical stability. In a fully implicit coupling, the subsystem reactions are updated within the iterations of the system-level time integrator until the coupling conditions are fulfilled consistently. This provides a strong numerical interaction between the subsystems but may require several expensive subsystem evaluations within a single time step. Explicit or loosely coupled approaches reduce this effort by advancing the subsystems using previously available, interpolated, or extrapolated coupling quantities. The reduced number of subsystem evaluations is obtained at the expense of an additional coupling error and, depending on the problem and step size, reduced numerical stability~\cite{Gomes2018,Schweizer_2015}. Semi-implicit approaches constitute an intermediate strategy in which selected sensitivity information is used to approximate the local response of a subsystem without requiring a complete subsystem evaluation for every iteration~\cite{Sicklinger2014,Schweizer_2014}.

Multirate co-simulation schemes pursue a related objective by advancing slow or computationally expensive subsystems with larger macro-steps and interpolating or extrapolating the coupling quantities in between~\cite{Gonzalez2011}. However, suitable coupling settings were found to depend strongly on the particular problem. More recently, explicit, loosely coupled schemes have been employed to parallelize multibody models for real-time applications, where algorithmic stability is improved by retaining the interface inertia on both sides of the partition~\cite{Fontana2026}. In both cases, each subsystem advances its own state continuously, such that the propagation of internal variables across omitted subsystem evaluations does not arise.

Of particular relevance to the present work is the semi-implicit MBS--FE coupling approach proposed by Busch and Schweizer \cite{BuschSchweizer}. Their method was developed in the context of a hybrid rotor--bearing model. The rotor was represented as a flexible multibody system, whereas the hydrodynamic bearing reactions were obtained from an FE discretization of the Reynolds equation. The multibody system was integrated using an implicit predictor--corrector scheme, and the FE subsystem supplied the corresponding bearing forces and torques. Busch and Schweizer compared a fully implicit, an explicit, and a semi-implicit coupling strategy. In the fully implicit formulation, the FE subsystem is evaluated during the corrector iterations of the MBS solver. The explicit formulation reduces this effort by using extrapolated FE outputs during these iterations. Their semi-implicit formulation instead introduces local sensitivity information such that the subsystem output can vary with the current coupling variables without performing a complete FE solution in every corrector iteration.

A central aspect of their formulation is that the required sensitivities are restricted to the comparatively small set of exchanged coupling variables rather than being evaluated with respect to the complete state vectors of the participating subsystems. This distinguishes their approach from earlier semi-implicit formulations based on Jacobians with respect to complete subsystem states and substantially reduces the dimension of the required sensitivity information~\cite{BuschSchweizer}. The local approximation is tailored to implicit predictor--corrector time integration and thereby combines feedback of the current coupling state with a reduced number of complete FE evaluations.

Busch and Schweizer further distinguish between two classes of coupled MBS--FE problems. In the general case, the FE subsystem itself contains time derivatives and consequently requires numerical time integration. In the special case considered in their numerical application, the FE problem is quasi-static and can be solved algebraically for the instantaneous coupling quantities. The latter applies to the reduced Reynolds problem used for their hydrodynamic bearings~\cite{BuschSchweizer}. Thus, although the general transient case is recognized within their coupling framework, the semi-implicit formulation demonstrated and evaluated in their application is based on a subsystem response that is primarily approximated with respect to the exchanged coupling variables. While the treatment of the transient case is excluded in~\cite{BuschSchweizer}, an extension of the semi-implicit approach to non-stationary FE subsystems is outlined in~\cite{Busch2012}. Although the corresponding Taylor expansion includes the partial time derivative of the FE subsystem output, this contribution is neglected in the resulting semi-implicit approximation. Consequently, the local approximation remains restricted to sensitivities with respect to the exchanged coupling variables.

The concept of reducing expensive subsystem evaluations by exploiting the comparatively low dimension of the coupling interface provides the methodological starting point of the present work. However, the introduction of constitutive models with evolving internal variables adds an additional state to the detailed subsystem that is not described by the instantaneous coupling kinematics alone. This distinction forms the basis for the research gap addressed in the following section.

\subsection{Research gap}

The semi-implicit coupling approach of Busch and Schweizer reduces the number of computationally expensive subsystem evaluations by locally approximating the subsystem response with respect to the coupling variables. Although their framework distinguishes between quasi-static and transient finite-element subsystems, the semi-implicit approximation is formulated in terms of sensitivities of the subsystem output with respect to the exchanged coupling variables. This becomes insufficient when the coupled subsystem possesses an evolving internal state. For a history-dependent subsystem with imposed kinematics~$\mathbf{z}$, the reaction force may be written as
\begin{equation}
    \mathbf{f} = \mathcal{B}(\mathbf{z},\mathbf{h}),
\end{equation}
where the internal variables $\mathbf{h}$ evolve according to the loading history. Consequently, both the internal state and the resulting reaction forces may change even if the instantaneous coupling kinematics remain unchanged, as in a relaxation process. If full subsystem evaluations are omitted, the existing Jacobian-based approximation does not provide a mechanism for propagating this internal state between successive subsystem calls. A local linearization solely with respect to the coupling variables can therefore not reproduce the complete subsystem evolution in such intervals. Furthermore, an update criterion that monitors only the kinematically induced approximation error cannot assess errors arising from the approximated evolution of the internal variables. Extending the semi-implicit coupling concept to history-dependent subsystems thus requires both an approximation of the temporal evolution between full subsystem evaluations and a separate error measure for the propagated internal state.

\subsection{Contributions and structure of the paper}

The contribution  provides the numerical extension for incorporating material models with accessible internal variables applied for a three-dimensional representation of elastomer components.  However, the presented framework is not restricted to a coupling between MBS and structural mechanics solved with FEA, instead, it suggests an efficient coupling for subsystems requiring internal variables in a black-box-like setting.

The paper is organized as follows. Section~\ref{sec:method_busch} defines the coupling problem and reviews semi-implicit co-simulation. Therewith, it lays the foundation for the subsequent Section~\ref{sec:extension}, which extends the original semi-implicit coupling for subsystems with internal variables. Besides explaining the necessity of extending for history-dependent subsystems, its three key additions are derived. These include the temporal force tangent, the internal-variable update, and a combined error estimator. Section~\ref{sec:linear_viscoelastic} describes the stepwise verification of the proposed framework by the example of linear viscoelasticity. Section~\ref{sec:sirm} transfers the method to nonlinear history-dependent subsystems, which is the key target. Nevertheless, the investigations using a linear-viscoelastic model allow for rigorous verification. Both demonstrations have in common that the black-box character of the coupled subsystem is preserved. Section~\ref{sec:discussion} discusses both limitations of the framework and approaches to further increase computational efficiency.  

\section{Coupling Framework and Foundations of the Semi-Implicit Approach}
\label{sec:method_busch}

\subsection{Coupling interface and black-box representation}
\label{sec:coupling_interface}

The coupled problem is considered in a partitioned formulation consisting
of an MBS subsystem and a spatially resolved FE subsystem. Following the
force/displacement coupling concept, the MBS provides kinematic
quantities as inputs to the FE subsystem, while the resulting interface
forces are returned to the MBS~\cite{BuschSchweizer}. Only the
quantities required at the coupling interface are exchanged between both
subsystems; the internal variables and degrees of freedom of either
subsystem do not have to be transferred.

At system level, the multibody dynamics constitute a finite-dimensional
initial-value problem. For an unconstrained MBS, or after an appropriate
coordinate reduction, the equations of motion can be written as a system
of second-order ordinary differential equations,
\begin{equation}
    \mathbf{M}(\bm q)\,\ddot{\bm q}
    +
    \bm f_{\omega}(\bm q,\dot{\bm q},t)
    =
    \bm f_{\mathrm{ext}}(\bm q,\dot{\bm q},t),
    \label{eq:mbs_eom}
\end{equation}
where $\bm q$ denotes the generalized coordinates, $\mathbf{M}$ the mass
matrix, and $\bm f_{\omega}$ collects configuration- and
velocity-dependent contributions, such as centrifugal, Coriolis, and
gyroscopic forces. The vector $\bm f_{\mathrm{ext}}$ contains the
contributions of all force elements acting on the multibody system,
including the reaction forces returned by coupled subsystems. In the
presence of algebraic constraints, the corresponding MBS formulation
generally results in a system of differential-algebraic equations rather
than ordinary differential equations.

\begin{figure}[htbp]
    \centering
    \includegraphics[width=0.5\linewidth]{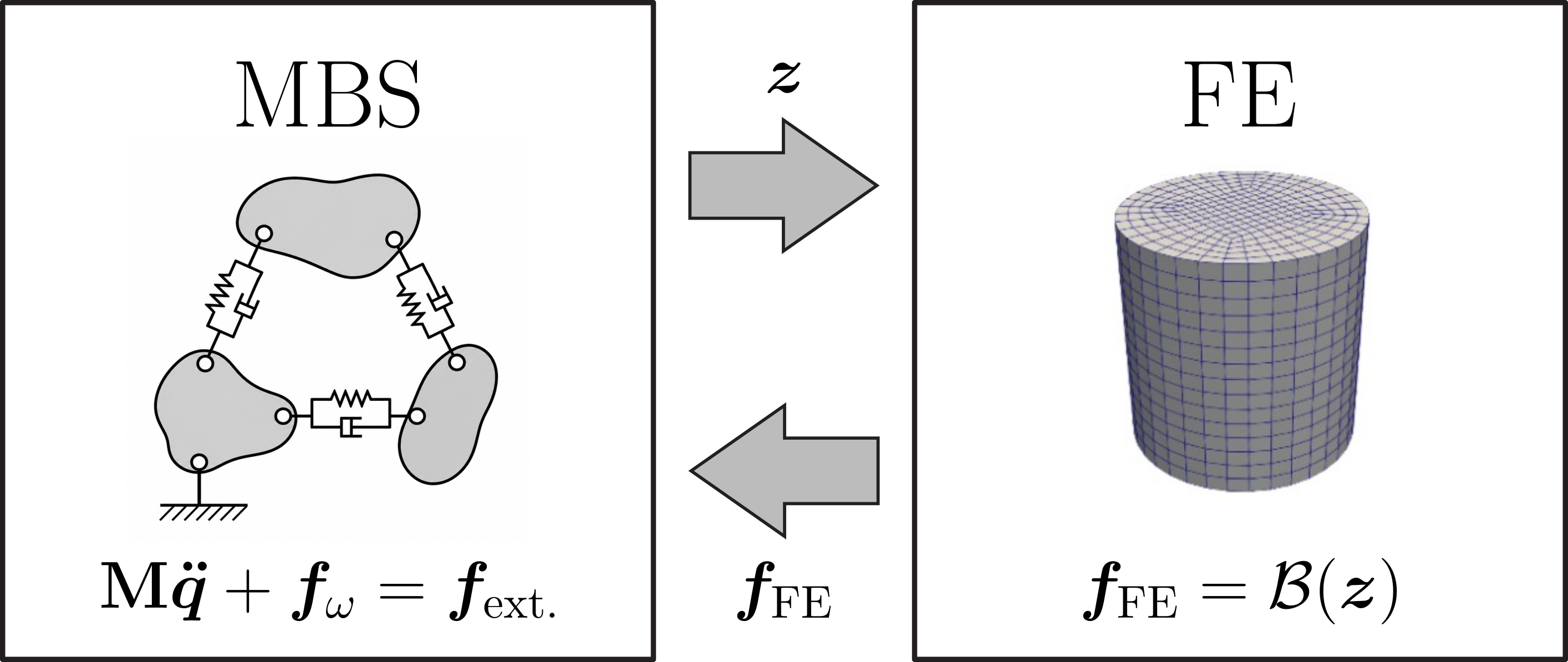}
    \caption{Force--displacement coupling between schematic MBS and FE models based on the framework of~\cite{BuschSchweizer}.}
    \label{fig:coupling_busch}
\end{figure}

The kinematic quantities required by the FE subsystem are extracted from
the current MBS state and collected in the coupling vector
\begin{equation}
    \bm z = \mathcal{Z}(\bm q),
    \label{eq:coupling_vector}
\end{equation}
where $\mathcal{Z}$ denotes the corresponding kinematic mapping. In the
present implementation, $\bm z$ contains translational relative
displacements. Depending on the particular coupling problem, the
interface could in principle be extended by rotational quantities or
other independently prescribed kinematic variables.

In contrast to the finite-dimensional MBS equations, the detailed
subsystem generally originates from one or several partial differential
equations describing spatially distributed fields. In abstract form,
the underlying boundary-value or initial-boundary-value problem may be
written as
\begin{equation}
    \mathcal{P}
    \left(
        \bm u(\bm x,t);
        \bm z(t)
    \right)
    =
    \bm 0
    \qquad
    \text{in } \mathbf{\Omega} ,
    \label{eq:general_pde}
\end{equation}
supplemented by the corresponding boundary and, if required, initial
conditions. Here, $\bm u$ represents the field variables of the detailed subsystem and $\bm z$ enters through the coupling boundary conditions.
Depending on the physical problem, the governing equations may be
quasi-static or transient. In the present examples, the FE momentum balance is treated quasi-statically, while the constitutive internal variables evolve in time. Inertia of the FE discretization is not considered.

After spatial discretization, the field problem contains a potentially
large number of FE degrees of freedom. For the mechanical coupling
considered here, the displacement vector is partitioned into free and
prescribed degrees of freedom,
\begin{equation}
    \bm u_{\mathrm{FE}}
    =
    \begin{bmatrix}
        \bm u_f \\
        \bm u_D
    \end{bmatrix},
    \label{eq:fe_dof_partition}
\end{equation}
where $\bm u_D$ contains the interface displacements prescribed by the
coupling state $\bm z$ and $\bm u_f$ comprises the remaining unknown FE
degrees of freedom. Correspondingly, the residual vector is partitioned
as
\begin{equation}
    \bm R
    =
    \begin{bmatrix}
        \bm R_f \\
        \bm R_D
    \end{bmatrix}.
    \label{eq:fe_residual_partition}
\end{equation}
For a prescribed coupling state, the free degrees of freedom are
determined from the discrete equilibrium equations
\begin{equation}
    \bm R_f
    \left(
        \bm u_f,
        \bm u_D
    \right)
    =
    \bm 0.
    \label{eq:fe_equilibrium}
\end{equation}
The residual associated with the prescribed degrees of freedom contains
the corresponding interface reactions, from which the resultant force
$\bm f_{\mathrm{FE}}$ returned to the MBS is obtained.

For the coupling algorithm, however, the detailed equations of the FE
subsystem are not required explicitly. Its spatial discretization,
geometry, constitutive formulation, internal solution variables, and
nonlinear solution procedure remain encapsulated within the subsystem.
The term \emph{black box} is used in this sense throughout the present
work: the coupling algorithm interacts with the subsystem through its
defined inputs and outputs, without requiring access to its internal
equations or matrices. The data exchange may be realized by an in-process call, as in the present implementation, or between independent programs, for instance via shared memory~\cite{Ambrosio2009}. The method presented in this contribution is independent of the aforementioned choice of implementation. 

For a subsystem whose current reaction is uniquely determined by the current coupling state, the complete FE evaluation can therefore be represented by the nonlinear input--output mapping
\begin{equation}
    \bm f_{\mathrm{FE}}
    =
    \mathcal{B}(\bm z).
    \label{eq:fe_blackbox}
\end{equation}
The operator $\mathcal{B}$ represents the complete numerical subsystem evaluation, including the transfer of the prescribed kinematics, the solution of the spatially discretized field equations, and the evaluation of the resulting interface reactions. 


Despite the low-dimensional interface, each evaluation of $\mathcal{B}$ can be expensive (see Sect.~\ref{sec:background}). Since an implicit MBS integrator may request it repeatedly within a single time step, direct evaluation can dominate the cost of the coupled simulation. This motivates coupling strategies that retain the low-dimensional input--output interface while reducing the number of complete black-box evaluations.

\subsection{Jacobian-based semi-implicit approximation}
\label{sec:semiimplicit_baseline}

To reduce the number of computationally expensive black-box evaluations,
Busch and Schweizer~\cite{BuschSchweizer} proposed a semi-implicit
coupling approach in which the force response is locally approximated
with respect to the coupling variables. In the following, $n$ denotes
the time step and $k$ the corrector iteration within the time step.

Starting from the black-box relation
$\bm f_{\mathrm{FE}}=\mathcal{B}(\bm z)$, the force response at the
current coupling state $\bm z_{n+1}^{k}$ can be expanded about the last
evaluated state $\bm z_n$ by a Taylor series,
\begin{equation}
    \bm f_{n+1}^{k}
    =
    \bm f_n
    +
    \left.
    \frac{\partial \bm f}{\partial \bm z}
    \right|_n
    \left(
        \bm z_{n+1}^{k}-\bm z_n
    \right)
    +
    \mathcal{O}
    \left(
        \left\|
        \bm z_{n+1}^{k}-\bm z_n
        \right\|^2
    \right),
    \label{eq:taylor_force}
\end{equation}
where
\begin{equation}
    \bm f_n=\mathcal{B}(\bm z_n).
\end{equation}
Truncating the Taylor series after the linear term yields the
first-order approximation
\begin{equation}
    \bm f_{n+1}^{k}
    \approx
    \bm f_n
    +
    \mathbf{J}_n
    \left(
        \bm z_{n+1}^{k}-\bm z_n
    \right),
    \label{eq:semiimplicit_force}
\end{equation}
or in alternative notation
\begin{equation}
    \mathcal{L}_n(\bm z)
    :=
    \bm f_n
    +
    \mathbf{J}_n
    \left(
        \bm z-\bm z_n
    \right),
    \qquad
   \bm f_{n+1}^k
    \approx
    \mathcal{L}_n
    \left(
        \bm z_{n+1}^k
    \right),
    \label{eq:local_linearization}
\end{equation}
with the coupling Jacobian
\begin{equation}
    \mathbf{J}_n
    :=
    \left.
    \frac{\partial \bm f}{\partial \bm z}
    \right|_n .
    \label{eq:coupling_jacobian}
\end{equation}

The Jacobian contains the sensitivities of the force output with respect
to the coupling variables only, rather than with respect to the complete
state of the FE subsystem. This is a central feature of the approach of
Busch and Schweizer~\cite{BuschSchweizer}. If these derivatives are
not available analytically, the individual columns of the Jacobian can
be approximated numerically by finite differences. For
$j=1,\ldots,m$, with $m=\dim(\bm z)$,
\begin{equation}
    \left(\mathbf{J}_n\right)_{:,j}
    \approx
    \frac{
        \mathcal{B}
        \left(
            \bm z_n+\delta z_j\bm e_j
        \right)
        -
        \mathcal{B}(\bm z_n)
    }{
        \delta z_j
    },
    \label{eq:jacobian_fd}
\end{equation}
where $\bm e_j$ denotes the $j^\text{th}$ unit vector and $\delta z_j$ is a
small perturbation of the corresponding coupling variable.

Consequently, the numerical computation of the Jacobian requires
$m$ additional evaluations of the FE subsystem. Since the perturbed evaluations are mutually
independent, they can be performed in parallel and, if evaluated
simultaneously, also in parallel with the unperturbed black-box
evaluation $\mathcal{B}(\bm z_n)$~\cite{BuschSchweizer}.
In short, once $\bm f_n$ and $\mathbf{J}_n$ are available, the force
response required during the corrector iterations can be obtained from
Eq.~\eqref{eq:semiimplicit_force} without repeatedly evaluating the
complete FE subsystem.

\subsection{Baseline error estimation and update strategy}
\label{sec:baseline_error}

The semi-implicit approach of Busch and Schweizer was further extended
such that the local approximation may be reused over several time steps,
thereby reducing the number of complete black-box evaluations even
further~\cite{BuschSchweizer}. To decide whether the current
linearization remains sufficiently accurate or a new evaluation of the
FE subsystem is required, an a priori estimate of the linearization
error is employed. In co-simulation, error estimators are more commonly used to control the macro-step size~\cite{Meyer2021}. In the present framework, in contrast, the estimate does not alter the step size of the MBS integrator but determines whether the current local approximation can be reused or a complete black-box evaluation is required.

In the following, $n$ denotes the time-step index, whereas $\ell$ denotes
the index of complete black-box evaluations. Hence, successive values of
$\ell$ do not necessarily correspond to successive time steps.

After a complete black-box evaluation at $\bm z_\ell$, the actual deviation
of the previously employed linearization from a full FE call can be determined as
\begin{equation}
    d_\ell
    =
    \left\|
        \mathcal{B}(\bm z_\ell)
        -
        \mathcal{L}_{\ell-1}(\bm z_\ell)
    \right\|.
    \label{eq:previous_linearization_defect}
\end{equation}
Using this information, Busch and Schweizer construct an a priori
second-order estimate for the error of the current linearization. In the
present notation, it can be written as
\begin{equation}
    \varepsilon_{n+1}
    \approx
    \frac{
        \left\|
            \mathcal{B}(\bm z_\ell)
            -
            \mathcal{L}_{\ell-1}(\bm z_\ell)
        \right\|
    }{
        \left\|
            \mathcal{B}(\bm z_\ell)
            -
            \mathcal{B}(\bm z_{\ell-1})
        \right\|^2
    }
    \left\|
        \mathcal{L}_{\ell}(\bm z_{n+1})
        -
        \mathcal{B}(\bm z_\ell)
    \right\|^2 .
    \label{eq:baseline_error_estimator}
\end{equation}
Since
\begin{equation}
    \mathcal{L}_{\ell}(\bm z_{n+1})
    -
    \mathcal{B}(\bm z_\ell)
    =
    \mathbf{J}_{\ell}
    \left(
        \bm z_{n+1}-\bm z_\ell
    \right),
\end{equation}
the estimator can equivalently be expressed as
\begin{equation}
    \varepsilon_{n+1}
    \approx
    \frac{
        \left\|
            \mathcal{B}(\bm z_\ell)
            -
            \mathcal{L}_{\ell-1}(\bm z_\ell)
        \right\|
    }{
        \left\|
            \mathcal{B}(\bm z_\ell)
            -
            \mathcal{B}(\bm z_{\ell-1})
        \right\|^2
    }
    \left\|
        \mathbf{J}_{\ell}
        \left(
            \bm z_{n+1}-\bm z_\ell
        \right)
    \right\|^2 .
    \label{eq:baseline_error_estimator_jacobian}
\end{equation}
If the estimated error remains below a user-defined tolerance, the complete black-box evaluation is omitted and the force response is
obtained from the current approximation
$\mathcal{L}_{\ell}(\bm z_{n+1})$. Otherwise, the FE subsystem is
evaluated at the current coupling state, defining a new black-box
evaluation point and requiring an update of the local approximation and its Jacobian.
The force-related indicator has the dimension of force. Its denominator may approach zero when the reaction forces at two successive FE reference evaluations are nearly identical, so that errors may be overestimated. 

During initialization, the subsystem is evaluated fully implicitly until sufficient reference information is available to evaluate the error indicators. The semi-implicit framework is activated only after this start-up phase of $N_\text{init}$ full evaluations.

\section{History-Aware Extension for Subsystems with Internal Variables}\label{sec:extension}

\subsection{History-dependent black-box representation}
\label{sec:setting}

For black-boxes with history-dependent behavior, internal variables~$\bm{h}$ are required to describe the force response against the background of the system's history. Depending on the underlying constitutive model within the black-box, these variables might for instance be viscous strains, overstresses, or variables describing the evolution of effects on micro-level. As a consequence, the output of the subsystem is no longer uniquely determined by the coupling vector~$\bm{z}$ and the black-box is adapted to
\begin{equation}
    \bm{f}_\text{FE} = \mathcal{B}(\bm{z},\bm{h},t).
\end{equation}
The black-box evaluation maps the prescribed end-point coupling state~$\bm{z}$, the committed internal state at the start of an integration interval~$\bm{h}$ and the time increment to a reaction force, and, additionally, an updated internal state. Thus, internal variables must be exportable and assignable.

Consequently, the approach summarized in the previous section needs to be extended to account for the dependency on internal variables~$\bm{h}$.

\begin{figure}[h!]
    \centering
    \includegraphics[width=0.5\linewidth]{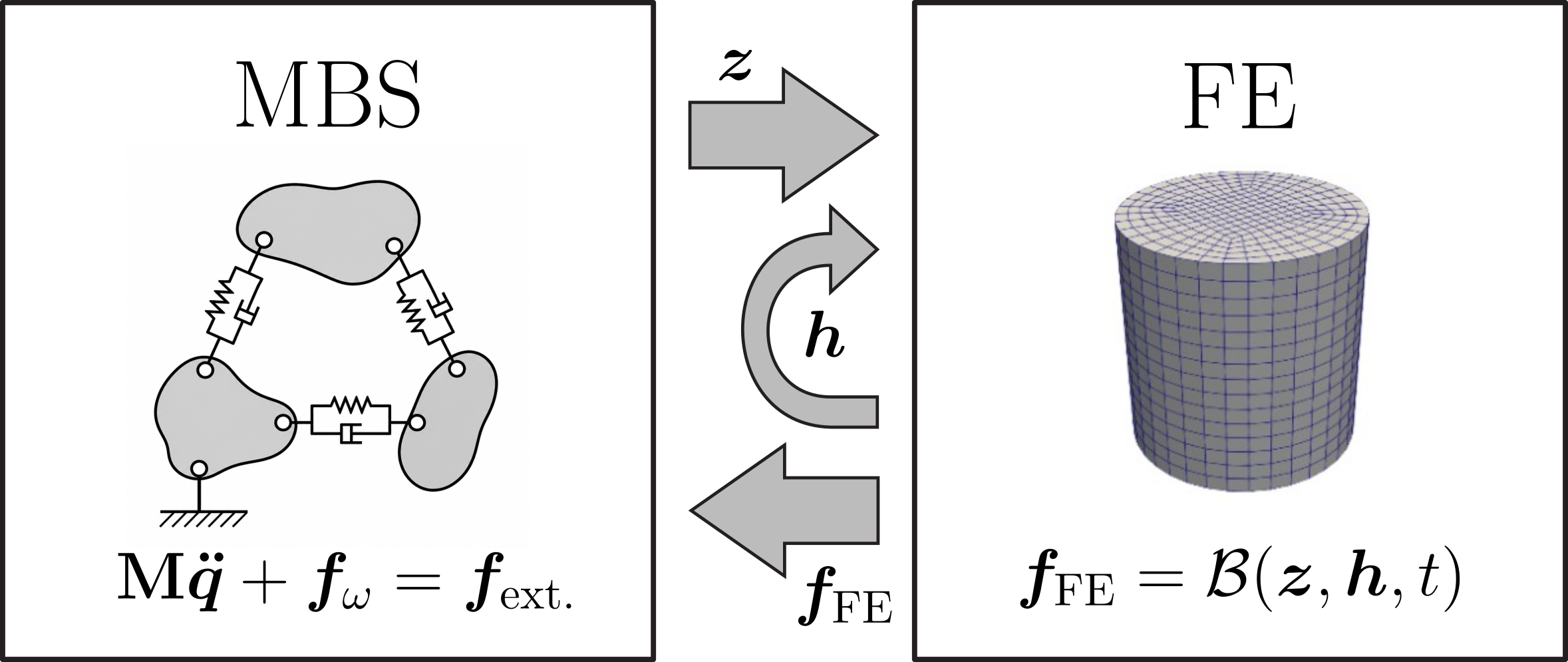}
    \caption{Force--displacement coupling between schematic MBS and FE models with internal variables.}
    \label{fig:coupling_novel}
\end{figure}

The internal variables represent the state that has to be transferred between successive subsystem evaluations. A subsystem call therefore provides not only the force response but also an updated candidate state of the internal variables. Since the MBS acts as the master subsystem and its time integration is implicit, several trial states may be evaluated within the corrector iterations of a single time step. Only the internal state associated with the finally accepted MBS state may be committed and used as history for subsequent
subsystem calls~(see Fig.~\ref{fig:coupling_novel}). Hence, also for a fully implicit framework, correct handling of internal variables~$\bm{h}$ is crucial in co-simulations. For instance, internal variables must only be updated and committed after a successful MBS integration step. However, extending the semi-implicit approach requires further adaptations, which will be introduced in the following sections. Before, the limitations of the semi-implicit framework from the pre-existing works by Busch and Schweizer for systems with internal variables will be illustrated.

\FloatBarrier

\subsection{Limitation of a purely kinematics-based approximation}\label{sec:limitations}
Identical coupling states $\bm z$ do not necessarily
produce identical force responses. Moreover, the internal state may
continue to evolve even if the coupling kinematics remain unchanged.
Hence, an approximation based exclusively on the increment
$\Delta \bm{z} :=\bm z-\bm z_\ell$ cannot generally reproduce the evolution of a
history-dependent subsystem.

This limitation can be illustrated by a relaxation test using the
generalized Maxwell model introduced in Sec.~\ref{sec:background} as a simple
example of viscoelastic behavior. Following an instantaneous change of
the prescribed displacement, the force response decreases over time
while the displacement is held constant. Assuming that the subsystem has
been fully evaluated immediately after the displacement change, the
subsequent coupling increment with respect to the last black-box
evaluation $\ell$ is
\begin{equation}
    \Delta\bm z
    =
    \bm z_{n+1}-\bm z_\ell
    =
    \bm 0.
\end{equation}
Accordingly, the baseline semi-implicit approximation yields
\begin{align}
    \bm f_{n+1}
    &\approx
    \mathcal{L}_\ell(\bm z_{n+1})
    =
    \mathcal{L}_\ell(\bm z_\ell+\Delta\bm z)
    \nonumber\\
    &=
    \bm f_\ell
    +
    \mathbf{J}_\ell\Delta\bm z
    =
    \bm f_\ell . \label{eqn:relaxation_fails}
\end{align}
Likewise, the corresponding kinematics-based error estimator vanishes,
since its current increment depends on
$\mathbf{J}_\ell\Delta\bm z$,
\begin{equation}
    \varepsilon_{n+1}(\Delta\bm z=\bm 0)=0.
\end{equation}
Consequently, it suggests
\begin{equation}
    \dot{\bm{f}}_\text{FE} =\bm{0},
\end{equation}
whereas a history-dependent subsystem may exhibit
\begin{equation}
    \dot{\bm h}\neq\bm 0
    \qquad\text{and}\qquad
    \dot{\bm f}_{\mathrm{FE}}\neq\bm 0.
\end{equation}
Thus, the evolution of the subsystem response cannot generally be parametrized by changes in the kinematics~$\bm{z}$ alone.

\subsection{Temporal extension of the force approximation}\label{sec:temporal_extension}
To account for changes of the force response that occur independently
of changes in the coupling kinematics, the baseline approximation is
extended by a temporal term,
\begin{equation}
    \bm{f}_{n+1}^k
    \approx
    \bm{f}_\ell
    +
    \mathbf{J}_\ell
    \left(
        \bm{z}_{n+1}^k-\bm{z}_\ell
    \right)
    +
    \left.
    \bm{\dot{f}}_\ell
    \right|_{\bm{z}=\mathrm{const.}}
    \left(
        t_{n+1}-t_\ell
    \right).
    \label{eq:temporal_force_approximation}
\end{equation}
The derivative
$\left.\bm{\dot{f}}_\ell\right|_{\bm{z}=\mathrm{const.}}$
describes the temporal evolution of the force response at fixed coupling
kinematics. For
$\bm{f}_{\mathrm{FE}}=\mathcal{B}(\bm{z},\bm{h},t)$,
the chain rule gives
\begin{equation}
    \left.
    \bm{\dot{f}}
    \right|_{\bm{z}=\mathrm{const.}}
    =
    \frac{\partial\mathcal{B}}{\partial\bm{h}}
    \bm{\dot{h}}
    +
    \frac{\partial\mathcal{B}}{\partial t}.
    \label{eq:force_time_derivative}
\end{equation}
Hence, the temporal derivative implicitly accounts for the evolution of
the internal variables. However, these summands on the right-hand side are not explicitly available to the coupling algorithm.

Consistent with the black-box character of the subsystem with in general unknown analytical derivatives, the temporal derivative is approximated numerically. Let $\bm{h}_{\ell^-}$ denote the committed internal state at the beginning of the reference integration. Starting from the newly accepted internal state $\bm{h}_{\ell}$, an additional subsystem evaluation is performed over a small temporal perturbation $\delta t$ while the coupling kinematics $\bm{z}_\ell$ are held fixed, 
\begin{equation}
    \left.
    \bm{\dot{f}}_\ell
    \right|_{\bm{z}=\mathrm{const.}}
    \approx
    \frac{
        \mathcal{B}
        \left(
            \bm{z}_\ell,
            \bm{h}_{\ell},
            t_\ell+\delta t
        \right)
        -
        \mathcal{B}
        \left(
            \bm{z}_\ell,
            \bm{h}_{\ell^-},
            t_\ell
        \right)
    }{
        \delta t
    }.
    \label{eq:force_temporal_fd}
\end{equation}
The evaluation at $t_\ell+\delta t$ represents a temporal probe of the subsystem in which its internal state is allowed to evolve over $\delta t$, while the prescribed coupling state remains unchanged. The perturbations~$\delta z$ and~$\delta t$ are prescribed coupling parameters as listed in Appendix~\ref{appendix}. Their selection involves a trade-off between finite-difference truncation errors and sensitivity to numerical noise arising from the FE solver tolerances.

Consequently, the extended local approximation is defined as
\begin{equation}
    \mathcal{L}_\ell(\bm{z},t) := \bm{f}_\ell + \mathbf{J}_\ell (\bm{z}-\bm{z}_\ell) +     \left.
    \bm{\dot{f}}_\ell
    \right|_{\bm{z}=\mathrm{const.}}(t-t_\ell).
\end{equation}
Applying the extension to the relaxation example with $\Delta \bm{z} = \bm{0}$, it yields
\begin{align}
    \bm{f}_{n+1}^k &\approx \mathcal{L}_\ell(\bm{z}_\ell+\Delta \bm{z},t_{n+1}) = \mathcal{L}_\ell(\bm{z}_\ell,t_{n+1})\\ &= \bm{f}_\ell + \bm{\dot{f}}_\ell (t_{n+1}-t_\ell) \neq \bm{f}_\ell \quad \text{if} \quad \bm{\dot{f}}_\ell \neq \bm{0}
\end{align}
Thus, the temporal force evolution that is absent from the purely kinematics-based approximation can therefore be represented.

However, extending the force approximation alone is not sufficient for a history-dependent subsystem. If complete black-box evaluations are omitted, the internal state required for subsequent subsystem calls must also be propagated consistently. This extension is addressed in the following section.

\subsection{Propagation of internal variables}\label{sec:temporal_propagation}
The previous extension eliminates the problems with the evolution of the force response while approximating. Yet, the evolution of internal variables has not been addressed. It is required when a full subsystem call without approximation is conducted; otherwise, the available internal state does not match the evolved internal state, so that in general
\begin{equation}
    \mathcal{B}(\bm{z}_{n+1},\bm{h}_n,t_{n+1}) \neq \mathcal{B}
    (\bm{z}_{n+1},\bm{h}_\ell,t_{n+1}).
\end{equation}
Therefore, the internal state required for subsequent subsystem calls must be propagated consistently as well. Analogously to the force evolution, the internal variables are approximated locally with respect to kinematics and time
\begin{equation}
    \bm h_{n}
    \approx
    \bm h_\ell
    +
     \mathbf{H}_\ell^z
    \left(
        \bm{z}_{n}-\bm{z}_\ell
    \right)
    +
    \bm{\dot h}_\ell
    \left(
        t_{n}-t_\ell
    \right)
\end{equation}
if the last complete black-box evaluation $\ell$ occurred before
$t_n$. Note that the time increment is $\Delta t = t_{n}-t_\ell$ and the kinematic increment is $\Delta \bm{z} = \bm{z}_n-\bm{z}_\ell$, so that the result approximates the internal state~$\bm{h}_n$. This is because the FE subsystem expects the last accepted internal variables from the previous time step~$t_n$. The aforementioned extrapolation of internal variables is performed when a new full FE solve is required; during approximated force evaluations, no internal state is committed.

For material models with characteristic relaxation times, both the temporal perturbation $\delta t$ and the extrapolation interval $\Delta t_h$ must be considered relative to the relevant material time scales. While excessively large perturbations may reduce the accuracy of the estimated temporal sensitivities, the accuracy of the first-order history propagation decreases with increasing extrapolation intervals.

The kinematic change rate~$\mathbf{H}_{\ell}^z$ is computed from the same perturbation calls that are needed to determine the Jacobian~$\mathbf{J}_\ell$ in the baseline framework. Similarly to the latter, the derivatives are approximated by finite differences with analogous notation
\begin{equation}
    \left(\mathbf{H}_\ell^z \right)_{:,j}
    \approx
    \frac{
        \bm{h}_\ell^{\delta z_j}
        -
        \bm{h}_\ell
    }{
        \delta z_j
    },
    \label{eq:jacobian_fd_1}
\end{equation}
where $\bm{h}_\ell^{\delta z_j}$ denotes the internal state returned by a probe
\begin{equation}
    \mathcal{B} \left(\bm{z}_\ell +\delta z_j\bm e_j , \bm{h}_{\ell},t_\ell  \right)
\end{equation}
advancing the subsystem by $\delta z_j$ in the $j^{\text{th}}$ direction at fixed time~$t_\ell$.

The temporal change rate of the internal variables~$\bm{\dot{h}}_\ell$ can be obtained from the same temporal probe that is used to determine the temporal force derivative. Denoting by $\bm h_\ell^{\delta t}$ the internal state returned by this probe after advancing the subsystem by $\delta t$ at fixed coupling kinematics $\bm z_\ell$, the rate is approximated as
\begin{equation}
    \bm{\dot{h}}_\ell \approx \frac{\bm{h}_\ell^{\delta t}-\bm{h}_\ell}{\delta t}.
\end{equation}
Consequently, no additional black-box evaluation is required for the propagation of $\bm h$.

\subsection{Error estimation for force and history evolution} \label{sec:error_estimation}
The extended history-aware approximation combines two concepts --- the approximation of the force  and the propagation of internal variables. Both introduce approximation errors that need to be considered in the update criterion. Since they represent different approximation mechanisms, two separate error estimators $\varepsilon_\text{f}$ and $\varepsilon_\text{h}$ are employed.

The existing force-related error indicator~$\varepsilon_\text{f}$ for the Jacobian-based force approximation is retained to assess the validity of the local force linearization.

The history-related error indicator $\varepsilon_\text{h}$ is derived from the local Taylor expansion of $\bm h$ about the reference state $(\bm z_\ell,t_\ell)$. For history-dependent subsystems, this expansion is understood with respect to a prescribed initial material state and an assumed evolution of the coupling kinematics. Thus, the internal state is not assumed to be independent of the preceding loading path. The extension reads
\begin{equation}
\begin{split}
\bm h\!\left(\bm z_\ell+\Delta\bm z,\; t_\ell+\Delta t\right)
 &= \bm h_\ell
 + \mathbf{H}^{z}_\ell\,\Delta\bm z
  + \dot{\bm h}_\ell\,\Delta t \\[2pt]
 &+ \tfrac{1}{2}\Bigg[
      \sum_{j=1}^{m}\sum_{k=1}^{m}
      \left(\mathbf{H}^{zz}_\ell\right)_{:,j,k}\Delta z_j\,\Delta z_k
    + 2\sum_{j=1}^{m}
      \left(\mathbf{H}^{zt}_\ell\right)_{:,j}\Delta z_j\,\Delta t
    + \ddot{\bm h}_\ell\,(\Delta t)^{2}
   \Bigg] \\[2pt]
 &+ \mathcal{O}\!\left(\left\|(\Delta\bm z,\Delta t)\right\|^{3}\right),
\end{split}
\label{eq:taylor_h}
\end{equation}
with the first-order sensitivities
\begin{equation}
\left(\mathbf{H}^{z}_\ell\right)_{:,j}
  = \frac{\partial\bm h}{\partial z_j}\bigg|_{t=\text{const.}},
\qquad
\dot{\bm h}_\ell
  = \frac{\partial\bm h}{\partial t}\bigg|_{\bm z=\text{const.}},
\label{eq:h_first}
\end{equation}
and the second-order terms
\begin{equation}
\left(\mathbf{H}^{zz}_\ell\right)_{:,j,k}
   = \frac{\partial^{2}\bm h}{\partial z_j\,\partial z_k}\bigg|_{\ell},
\qquad
\left(\mathbf{H}^{zt}_\ell\right)_{:,j}
   = \frac{\partial^{2}\bm h}{\partial z_j\,\partial t}\bigg|_{\ell},
\qquad
\ddot{\bm h}_\ell
   = \frac{\partial^{2}\bm h}{\partial t^{2}}\bigg|_{\bm z=\text{const.}} .
\label{eq:h_second}
\end{equation}
Here $\mathbf{H}^{z}_\ell$ and $\mathbf{H}^{zt}_\ell$ are $n_h\times m$ matrices,
whereas $\mathbf{H}^{zz}_\ell$ is a three-dimensional array.

While the constant and linear terms of Eq.~\eqref{eq:taylor_h} are used for the propagation of the internal variables, the leading neglected terms are used to construct an a priori history indicator. For reasons of computational cost, only the diagonal entries $\left(\mathbf{H}^{zz}_\ell\right)_{:,j,j}$ and the pure temporal term $\ddot{\bm h}_\ell$ are retained, whereas the off-diagonal entries $\left(\mathbf{H}^{zz}_\ell\right)_{:,j,k}$ with $j\neq k$ and the mixed temporal--kinematic terms $\mathbf{H}^{zt}_\ell$ are neglected. This simplification may be reconsidered depending on the characteristics of the black-box subsystem. The diagonal entries are obtained from kinematic probes, requiring $m$ additional subsystem calls at $2\delta z_j$, whereas the off-diagonal and mixed terms would require a further $m(m-1)/2$ and $m$ calls, respectively.

Including the second time derivative~$\bm{\ddot{h}}_\ell$ in the error estimator necessitates one additional black-box FE call. Analogously to the temporal FE call with fixed kinematics~$\bm{z}_\ell$ and input of internal variables~$\bm{h}_{\ell}$, $\bm{h}_\ell^{2\delta t}$ denotes the internal state returned by this probe after advancing the subsystem by $2\delta t$. The second time derivative is then approximated by
\begin{equation}
    \bm{\ddot{h}}_\ell \approx \frac{\bm{h}_\ell^{2\delta t} -2 \bm{h}_\ell^{\delta t} + \bm{h}_\ell}{\delta t^2}.
\end{equation}
Analogously, the retained second kinematic derivative is approximated by
\begin{equation}
    \left(\mathbf{H}^{zz}_\ell\right)_{:,j,j}
   \approx \frac{\bm{h}_\ell^{2\delta z_j} -2 \bm{h}_\ell^{\delta z_j} + \bm{h}_\ell}{\delta z_j^2}.
\end{equation}

The numerical evaluation of these sensitivities depends on the employed FE subsystem and its constitutive integration scheme. In particular, kinematic perturbations may be evaluated at fixed time or over a prescribed integration
interval, depending on the requirements of the subsystem. The resulting finite differences approximate sensitivities of the corresponding discrete update and must be interpreted in the context of the underlying integration and loading-path assumptions. The proposed coupling formulation does not prescribe a particular numerical procedure for obtaining these sensitivities.

Since the exposed internal variables may differ in physical dimension and characteristic magnitude, the error is evaluated in a scaled state space. For this purpose, the diagonal scaling matrix
\begin{equation}
    \mathbf{S}_h
    =
    \operatorname{diag}
    \left(
        h_1^\ast,\ldots,h_{n_h}^\ast
    \right)
\end{equation}
contains characteristic reference values of the individual internal variables or groups of physically equivalent variables. The corresponding scaled norm is defined as
\begin{equation}
    \left\|\bm{x}\right\|_{\mathbf{S}_h}
    :=
    \left\|
        \mathbf{S}_h^{-1}\bm{x}
    \right\|_2 .
\end{equation}
Both retained second-order contributions of Eq.~\eqref{eq:taylor_h} have the
dimension of $\bm h$ and are therefore rendered dimensionless by the same
scaling. Relating them to a reference state yields the history indicator

\begin{equation}
    \varepsilon_{\text{h},n} = \frac{1}{2\left\|\bm{h}_\text{ref}\right\|_{\mathbf{S}_h}}
  \left( \left\|\bm{\ddot{h}}_\ell\right\|_{\mathbf{S}_h}\Delta t_h^2
   + \sum_{j=1}^{m}\left\|\left(\mathbf{H}^{zz}_\ell\right)_{:,j,j}\right\|_{\mathbf{S}_h}
     \left(\Delta z_{h,j}\right)^{2}\right)
         \label{eq:eps_h}
\end{equation}
with the temporal and kinematic extrapolation increments
\begin{equation}
    \Delta t_h = t_n-t_\ell ,
    \qquad
    \Delta \bm{z}_h = \bm{z}_n-\bm{z}_\ell .
\end{equation}
Hence, the history indicator refers to the previously accepted and then propagated state, which provides the initial internal state for a potential reference update, whereas the force indicator assesses the current coupling force approximation.

In the present implementation, the reference magnitude is defined as the running maximum of the scaled norm of the internal variables over previously accepted states. The scaling only affects the error assessment and does not require access to the constitutive equations of the black-box subsystem.

The combined update criterion requires both the force- and the history-related error estimators to remain below their respective user-defined tolerances
\begin{equation}
    \varepsilon_\text{f} <\text{TOL}_\text{f} \quad \land \quad \varepsilon_\text{h} <\text{TOL}_\text{h}.
\end{equation}
A sufficiently accurate force approximation alone is not enough if the propagated internal state has become inaccurate, and vice versa. In addition, the number of consecutive accepted time steps without a reference update is limited as a fallback criterion.

If the combined criterion is fulfilled, the local approximation~$\mathcal{L}_\ell$ is reused and the internal variables~$\bm{h}$ are propagated. Otherwise, a complete black-box evaluation~$\mathcal{B}$ is required and a new reference state for the local approximation is established. Specifically, the quantities
\begin{equation}
    \bm{f}_\ell, \> \bm{h}_\ell, \quad \mathbf{J}_\ell, \> \bm{\dot{f}}_\ell, \>\mathbf{H}_\ell^z, \> \bm{\dot{h}}_\ell,\quad\mathbf{H}_\ell ^{zz}, \>  \bm{\ddot{h}}_\ell
\end{equation}
are updated.

\subsection{Complete history-aware coupling algorithm}
\begin{figure}[htbp]
\centering
\resizebox{0.99\linewidth}{!}{%
\begin{tikzpicture}[
    >=Latex,
    font=\small,
    every node/.style={align=center},
    block/.style={
        rectangle, rounded corners, draw,
        minimum height=9mm, text width=32mm, inner sep=2.5pt
    },
    prep/.style={
        rectangle, rounded corners, draw,
        minimum height=16mm, text width=20.5mm, inner sep=1.5pt,
        font=\scriptsize
    },
    base/.style={block, fill=gray!20},
    baseprep/.style={prep, fill=gray!20},
    novel/.style={block, fill=white},
    novelprep/.style={prep, fill=white},
    io/.style={
        trapezium, trapezium left angle=75, trapezium right angle=105, draw,
        minimum height=9mm, text width=48mm, inner sep=2.5pt, fill=white
    },
    decision/.style={
        diamond, draw, aspect=2.2, text width=28mm, inner sep=1pt, fill=white
    },
    line/.style={draw, -Latex}
]

\node[block, fill=gray!10, text width=70mm] (init) at (0,0)
{Initialization / establish first reference state};
\node[base, text width=45mm] (refcall) at (0,-2.35)
{Complete reference black-box evaluation\\[0.7mm]
$\mathcal B(\bm z_\ell,\bm h_{\ell^-},t_\ell)$\\
$\rightarrow\ \bm f_\ell,\bm h_\ell$};
\draw[line] (init.south) -- (refcall.north);

\node[baseprep] (jac) at (-3.6,-5.2)
{Kinematic probes\\ $\delta z_j$\\[0.6mm]
$\bm z_\ell+\delta z_j\bm e_j$\\
$\to\mathbf J_\ell,\mathbf H_\ell^z$};
\node[novelprep] (probe1) at (-1.2,-5.2)
{Kinematic probes\\ $2\delta z_j$\\[0.6mm]
$\bm z_\ell+2\delta z_j\bm e_j$\\
$\to\mathbf H_\ell^{zz}$};
\node[novelprep] (probe2) at (1.2,-5.2)
{Temporal probe\\ $\delta t$\\[0.6mm]
fixed $\bm z_\ell$\\
$\to\dot{\bm f}_\ell,\dot{\bm h}_\ell$};
\node[novelprep] (probe3) at (3.6,-5.2)
{Temporal probe\\ $2\delta t$\\[0.6mm]
fixed $\bm z_\ell$\\
$\to\ddot{\bm h}_\ell$};
\node[draw,dashed,rounded corners,inner xsep=2.7mm,inner ysep=5mm,
    fit=(jac)(probe1)(probe2)(probe3)] (prepbox) {};
\node[anchor=south west,font=\scriptsize,align=left,
    fill=white,inner sep=0.9pt]
    at ([xshift=1mm,yshift=0.6mm]prepbox.north west)
{Parallel auxiliary evaluations};
\draw[line] (refcall.south) -- (prepbox.north);

\node[base, text width=55mm] (corrector) at (0,-8.3)
{\texttt{ode23t}: predictor / corrector calls\\[0.7mm]
current trial state $\bm z_{n+1}^{\,k}$\\
$\displaystyle \bm f_{n+1}^{\,k}\approx
\mathcal L_\ell\!\left(\bm z_{n+1}^{\,k},t_{n+1}\right)$};
\draw[line] (prepbox.south) -- (corrector.north);

\node[io, text width=46mm] (validcall) at (0,-10.8)
{Accepted corrector state $\bm z_{n+1}$\\repeated additional call};
\draw[line] (corrector.south) --
 node[right,font=\scriptsize] {step accepted} (validcall.north);

\node[base, text width=31mm] (epsf) at (-2.2,-12.85)
{Force error\\indicator\\$\varepsilon_\mathrm f$};
\node[novel, text width=31mm] (epsh) at (2.2,-12.85)
{History error\\indicator\\$\varepsilon_\mathrm h$};
\coordinate (split) at (0,-11.75);
\draw (validcall.south) -- (split);
\draw[line] (split) -| (epsf.north);
\draw[line] (split) -| (epsh.north);

\node[decision] (criterion) at (0,-16)
{$\varepsilon_\mathrm f<\mathrm{TOL}_\mathrm f$\\$\land$\\
$\varepsilon_\mathrm h<\mathrm{TOL}_\mathrm h$?};
\coordinate (merge) at (0,-14.1);
\draw (epsf.south) |- (merge);
\draw (epsh.south) |- (merge);
\draw[line] (merge) -- (criterion.north);

\node[novel,text width=33mm] (retain) at (-3.1,-18.0)
{Retain reference\\no complete FE call\\$\ell=\mathrm{const.}$};
\node[novel,text width=41mm] (prop) at (3.1,-18.0)
{Propagate internal state\\[0.7mm]
$\displaystyle\bm h_n\approx\bm h_\ell$
$\displaystyle+\mathbf H_\ell^z(\bm z_n-\bm z_\ell)$\\
$\displaystyle+\dot{\bm h}_\ell(t_n-t_\ell)$};
\draw[line] (criterion.west) -|
 node[pos=.16,above,font=\scriptsize] {yes} (retain.north);
\draw[line] (criterion.east) -|
 node[pos=.16,above,font=\scriptsize] {no} (prop.north);

\draw[line] (retain.west) -- (-5.65,-18.0)
 -- node[midway,xshift=-4.0mm,font=\scriptsize,rotate=90,fill=white,inner sep=1pt] {next time step}
 (-5.65,-8.3) -- (corrector.west);
\draw[line] (prop.east) -- (5.65,-18.0)
 -- (5.65,-2.35) -- (refcall.east);

\node[rectangle,rounded corners,draw,fill=gray!20,
    minimum width=10mm,minimum height=4.5mm] at (-3.1,-19.7) {};
\node[anchor=west,font=\scriptsize] at (-2.5,-19.7) {existing baseline};
\node[rectangle,rounded corners,draw,fill=white,
    minimum width=10mm,minimum height=4.5mm] at (1.5,-19.7) {};
\node[anchor=west,font=\scriptsize] at (2.1,-19.7) {history-aware extension};
\end{tikzpicture}}
\caption{Compact flowchart of the proposed history-aware semi-implicit coupling algorithm. Existing baseline components are shaded in light gray, whereas newly introduced extensions are shown with white background.}
\label{fig:flowchart_algorithm}
\end{figure}
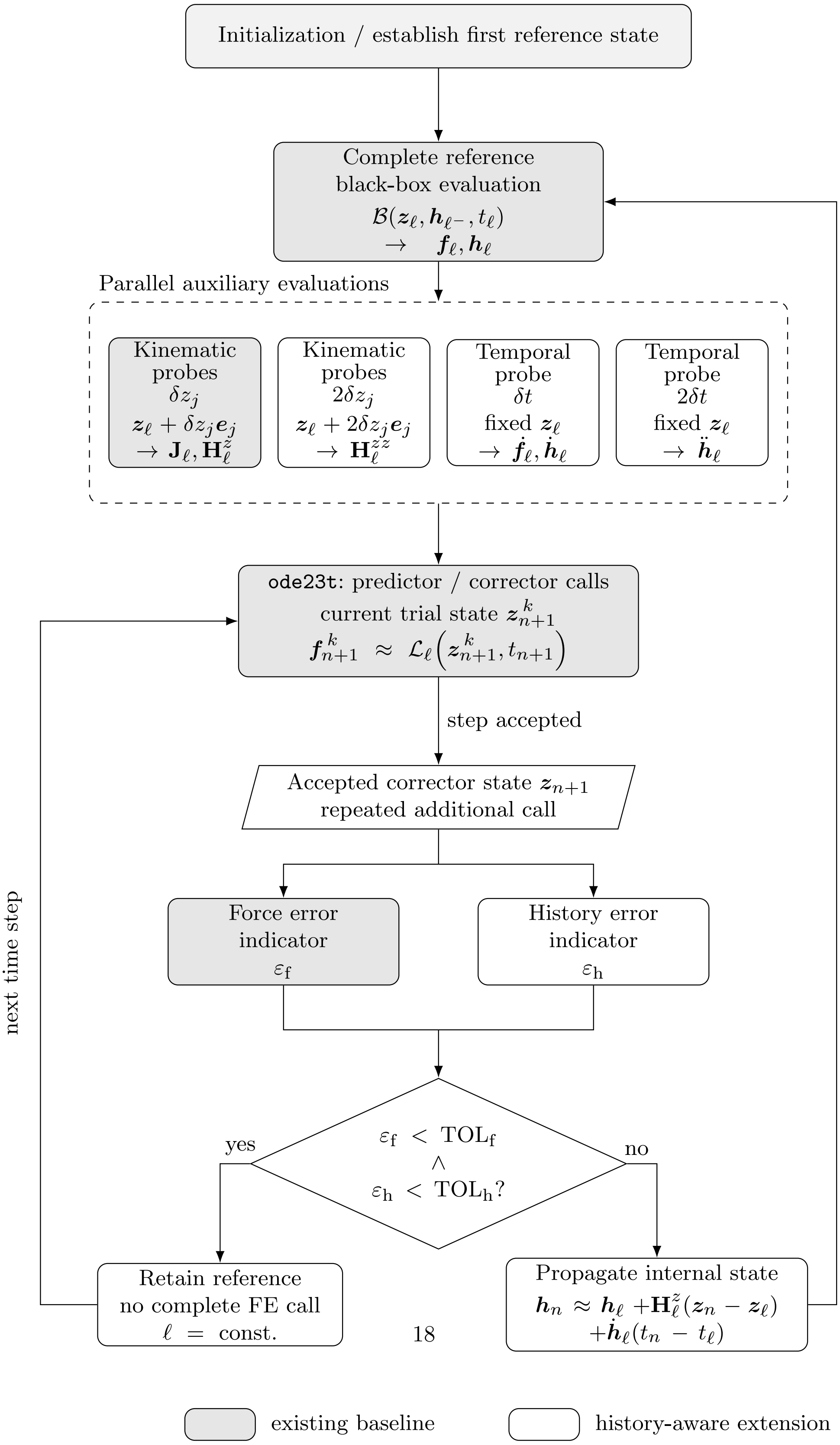

An overview of the complete extended algorithm is provided in Fig.~\ref{fig:flowchart_algorithm}. The flowchart differentiates between the baseline and the extended framework. Contrary to the baseline implementation, the reference FE call and the perturbation calls are not completely parallelized, since the perturbations build upon the internal state of the reference call. Thus, only the perturbations are independent and implemented in parallel. For the finite-difference implementation considered here, each reference update requires $2m+2$ perturbation evaluations in addition to the full FE reference evaluation, where $m$ denotes the number of coupling variables.

The MBS equations are integrated using \texttt{MATLAB}'s \texttt{ode23t}, an implicit trapezoidal solver with adaptive time-step control (see Appendix~\ref{appendix}). After the initialization phase, the subsystem reaction forces are approximated during the internal solver evaluations, whereas the error assessment and, if required, a complete FE reference evaluation are performed at accepted time steps. Internal variables are committed only for accepted MBS states.

\FloatBarrier
\section{Verification Using Linear Viscoelasticity}
\label{sec:linear_viscoelastic}

\subsection{Linear-viscoelastic reference model and verification setup}
\label{sec:linear_visco_reference}

Linear viscoelasticity is employed as the primary verification case for the
proposed history-aware coupling approach. It provides a well-defined
history-dependent subsystem response with characteristic material time
scales while avoiding additional effects associated with constitutive
nonlinearity. Consequently, the influence of the coupling approximation and
the temporal evolution of the internal variables can be investigated in a
controlled setting.

The material behavior is represented by an isotropic generalized Maxwell
model. Its shear relaxation modulus is expressed as
\begin{equation}
    G(t)
    =
    G_\infty
    +
    \sum_{i=1}^{N_\mathrm{M}}
    G_i
    \exp\left(-\frac{t}{\tau_i}\right),
    \label{eq:gm_relaxation}
\end{equation}
where $G_\infty$ denotes the long-term shear modulus, $G_i$ the modulus of
Maxwell branch~$i$, and $\tau_i$ the corresponding relaxation time. The Poisson ratio~$\nu$ is assumed to be time independent.

The history dependence of the constitutive response is represented by the
internal variables associated with the individual Maxwell branches. The
selected internal states of the FE subsystem are collected in
\begin{equation}
    \bm h
    =
    \begin{bmatrix}
        \bm h_1^\mathrm{T}
        &
        \cdots
        &
        \bm h_{N_\mathrm{M}}^\mathrm{T}
    \end{bmatrix}^{\mathrm{T}} .
    \label{eq:linear_history_vector}
\end{equation}
Here, $\bm h_i$ comprises the internal variables associated with Maxwell
branch~$i$ at the integration points of the FE model. These quantities are
exposed through the black-box interface for the history-aware coupling
procedure. The constitutive evolution equations themselves remain internal
to the FE subsystem and are not required by the coupling algorithm.

\begin{figure}[h!]
\centering
\begin{tikzpicture}[
    line join=round,
    edge/.style={draw=black!80, line width=0.5pt},
    blockarrow/.pic={
      \path[draw=black!65, fill=black!28, line width=0.4pt]
        (0,-0.13) -- (0.66,-0.13) -- (0.66,-0.27) -- (1.1,0)
        -- (0.66,0.27) -- (0.66,0.13) -- (0,0.13) -- cycle;},
]
  \def\cubeL{2.2}                         
  \coordinate (d) at (0.95,0.55);     
  \colorlet{gammac}{black!55}         

  \coordinate (A) at (0,0);   \coordinate (B) at (\cubeL,0);
  \coordinate (C) at (\cubeL,\cubeL); \coordinate (D) at (0,\cubeL);
  \coordinate (A2) at ($(A)+(d)$); \coordinate (B2) at ($(B)+(d)$);
  \coordinate (C2) at ($(C)+(d)$); \coordinate (D2) at ($(D)+(d)$);

  \fill[black!8]  (A) -- (B) -- (C) -- (D) -- cycle;          
  \fill[black!20] (B) -- (B2) -- (C2) -- (C) -- cycle;        
  \fill[gammac]   (D) -- (C) -- (C2) -- (D2) -- cycle;        

  \draw[edge] (A) -- (B) -- (C) -- (D) -- cycle;
  \draw[edge] (B) -- (B2) -- (C2) -- (C);
  \draw[edge] (D) -- (D2) -- (C2);

  \def\rollR{0.09}
  \foreach \x in {0.35,1.1,1.85}
    \draw[black!80, line width=0.4pt] (\x,-\rollR) circle (\rollR);
  \draw[black!80, line width=0.5pt] (-2*\rollR,-2*\rollR) -- (\cubeL+0.25,-2*\rollR);
  \foreach \x in {-0.15,0.05,...,2.35}
    \draw[black!60, line width=0.35pt] (\x,-2*\rollR) -- ++(-0.15,-0.15);
  \node[anchor=west] at (\cubeL+0.3,-2*\rollR) {$\Gamma_0$};

  \foreach \y in {0.35,1.1,1.85}
    \draw[black!80, line width=0.4pt] (-\rollR,\y) circle (\rollR);
  \draw[black!80, line width=0.5pt] (-2*\rollR,-2*\rollR) -- (-2*\rollR,\cubeL+0.25);
  \foreach \y in {0.05,0.25,...,2.45}
    \draw[black!60, line width=0.35pt] (-2*\rollR,\y) -- ++(-0.15,-0.15);

  \node[anchor=south east, inner sep=1pt] at ($(D2)+(-0.08,0.0)$) {$\Gamma_\mathrm{c}$};

  \draw[black!80, line width=0.4pt, |<->|, >=latex]
    ($(B2)+(0.35,0)$) -- node[right] {$L$} ($(C2)+(0.35,0)$);

  \begin{scope}[shift={(-1.45,0.0)}, ->, >=latex, line width=0.45pt]
    \draw (0,0) -- (0.55,0)  node[right, inner sep=1pt] {$x_1$};
    \draw (0,0) -- (0,0.55)  node[above, inner sep=1pt] {$x_3$};
    \draw (0,0) -- (0.43,0.25) node[above right, inner sep=0pt] {$x_2$};
  \end{scope}

  \coordinate (top) at ($(D)!0.5!(C2)$);
  \draw[->, >=latex, line width=0.6pt] (top) -- ++(0,0.8)
    node[right=1pt, pos=0.8] {$u_3 = z$};

  \coordinate (fetop) at ($(top)+(0,1.35)$);
  \coordinate (febot) at (0,-0.95);
  \node[draw=black, line width=0.5pt, inner sep=6pt,
        fit=(current bounding box)(fetop)(febot)] (fe) {};
  \node[font=\large, below=1pt] at (fe.north) {FE};
  \node[above=2pt] at (fe.south) {$f_\mathrm{FE} = F_3$};

  \def\arrgap{0.2}
  \coordinate (zin)  at ($(fe.west)+(-\arrgap-1.1, 0.42)$);  
  \coordinate (fout) at ($(fe.west)+(-\arrgap,   -0.42)$);  
  \pic at (zin) {blockarrow};
  \pic[rotate=180] at (fout) {blockarrow};
  \node[above=3.5mm] at ($(zin)+(0.55,0)$)   {$z$};
  \node[below=3.5mm] at ($(fout)+(-0.55,0)$) {$f_\mathrm{FE}$};

  \node[draw=black, line width=0.5pt, minimum width=1.6cm, minimum height=2.3cm,
        font=\large, anchor=east] at ($(fe.west)+(-2*\arrgap-1.1,0)$) {MBS};
\end{tikzpicture}
\caption{Single-element specimen for the linear-viscoelastic verification and
  its coupling to the MBS.}
\label{fig:cube_setup}
\end{figure}
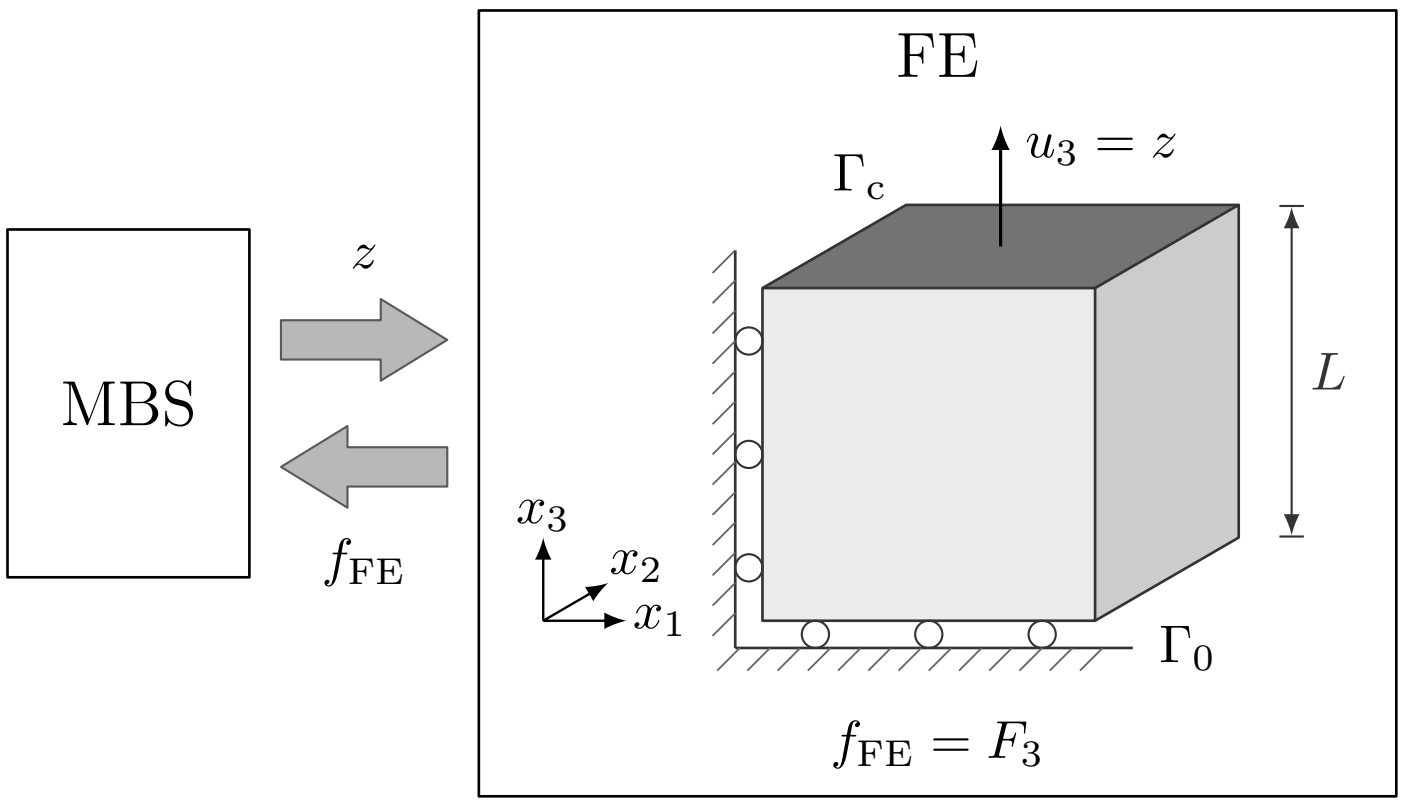

A cubic finite-element specimen with edge length~$L=10$\,mm is employed as a
deliberately simple three-dimensional test system and is discretized by a
single hexahedral element (see Fig.~\ref{fig:cube_setup}). Uniaxial loading is applied in the
$x_3$-direction. On the surface
$\Gamma_0$ at $x_3=0$, the axial displacement is constrained by
\begin{equation}
    u_3 = 0
    \qquad
    \text{on }
    \Gamma_0 ,
    \label{eq:linear_fixed_bc}
\end{equation}
whereas the opposite surface~$\Gamma_\mathrm{c}$ at $x_3=L$ represents the
coupling interface.

For the verification benchmarks, the general coupling interface is
deliberately reduced to a single translational coupling coordinate
\begin{equation}
    z=z_3 .
    \label{eq:linear_coupling_kinematics}
\end{equation}
Within the FE subsystem, this quantity is imposed as a Dirichlet boundary
condition,
\begin{equation}
    u_3=z
    \qquad
    \text{on }
    \Gamma_\mathrm{c}.
    \label{eq:linear_coupling_bc}
\end{equation}
The transverse displacements remain unconstrained on both surfaces such that
the specimen can undergo the lateral contraction associated with the
Poisson effect. The remaining rigid-body modes are suppressed by minimal
additional point constraints that do not restrict this transverse
deformation.

Although only one translational coordinate is exchanged through the
coupling interface, the subsystem itself remains fully three-dimensional.
This deliberately isolates the history-dependent coupling approximation
from effects associated with a multidimensional coupling interface while
retaining the three-dimensional FE and constitutive framework also used for
the nonlinear model in Sect.~\ref{sec:sirm}.

The resultant axial reaction force on the coupling surface constitutes the
mechanical output of the subsystem,
\begin{equation}
    f_\mathrm{FE}=F_3 .
    \label{eq:linear_fe_force}
\end{equation}
Accordingly, the quantities visible to the coupling algorithm are reduced
to the black-box mapping
\begin{equation}
    z
    \quad\longrightarrow\quad
    \left(
        f_\mathrm{FE},
        \bm h
    \right),
    \label{eq:linear_blackbox_mapping}
\end{equation}
whereas the spatial discretization, constitutive integration, and FE solution procedure remain internal to the subsystem. For the present verification, this interface is realized by an in-process call to the FE subsystem as described in Sect.~\ref{sec:coupling_interface}; this implementation choice does not affect the coupling formulation itself.

For the relaxation and prescribed dynamic benchmarks in
Sects.~\ref{sec:relaxation_benchmark}
and~\ref{sec:dynamic_loading_benchmark}, the generalized Maxwell model is
deliberately reduced to a single Maxwell branch. It is of the order of the slowest branch of the
multi-branch model,
\begin{equation}
    \tau \approx\tau_{\max},
    \label{eq:single_branch_tau}
\end{equation}
such that the subsystem possesses one unique characteristic material time scale (see also Appendix~\ref{appendix}). The purpose of this reduced model is not to reproduce the complete viscoelastic spectrum but to provide a controlled history-dependent
reference system.

\color{black}
For the coupled dynamic benchmark in Sect.~\ref{sec:coupled_dynamic_benchmark}, the complete multi-branch model is employed. The resulting distribution of relaxation times additionally demonstrates that the proposed coupling approach is not restricted to a subsystem governed by a single characteristic time scale. 

The parameters of the single- and multi-branch models used throughout the verification are summarized in Tables~\ref{tab:linear_visco_parameters} and~\ref{tab:prony_branches} in Appendix~\ref{appendix}.

Throughout the following verification, three formulations are distinguished. The fully implicit coupling serves as the reference and enforces a complete subsystem call at every MBS step, including corrector steps, such that no local approximation is carried out. The proposed history-aware semi-implicit coupling accounts for both the kinematics-based approximation and the temporal force evolution and controls the propagation of the internal variables using the history-related error indicator introduced in Sect.~\ref{sec:error_estimation}. For illustration, the original semi-implicit formulation with the purely kinematics-based local force approximation introduced in Sect.~\ref{sec:method_busch} is selectively employed. Unless stated otherwise, all formulations employ identical FE models, material parameters, loading conditions, time integration settings, and, for the semi-implicit cases, identical fully-implicit start-up phases for the error estimation. The time integration settings and coupling parameters used throughout the verification are summarized in Tables~\ref{tab:integration_settings}
and~\ref{tab:coupling_parameters} in Appendix~\ref{appendix}.

\subsection{Relaxation benchmark}
\label{sec:relaxation_benchmark}
The relaxation benchmark isolates the temporal evolution of the
history-dependent subsystem from changes in the coupling kinematics. For this purpose, the single-branch Maxwell model introduced in Sect.~\ref{sec:linear_visco_reference} is subjected to a finite displacement ramp followed by a holding phase. The prescribed coupling
motion is
\begin{equation}
    \bm z(t)
    =
    \begin{bmatrix}
        0 & 0 & z(t)
    \end{bmatrix}^{\mathrm T},
\end{equation}
with
\begin{equation}
    z(t)
    =
    \begin{cases}
        z_0\,t/t_\mathrm{r},
        & 0 \leq t \leq t_\mathrm{r},
        \\[1mm]
        z_0,
        & t>t_\mathrm{r},
    \end{cases}
    \label{eq:relaxation_loading}
\end{equation}
where $t_\mathrm{r}$ denotes the ramp duration and $z_0$ the final
displacement.


For the single Maxwell branch, the internal-variable contribution after the end of the ramp decays exponentially. Accordingly, the force response for
$t>t_\mathrm{r}$ can be written in the form
\begin{equation}
    F(t)
    =
    F_\infty
    +
    \Delta F_\mathrm{r}
    \exp\left(
        -\frac{t-t_\mathrm{r}}{\tau}
    \right),
    \label{eq:relaxation_analytical_force}
\end{equation}
where $F_\infty$ denotes the long-term equilibrium force. 
Equation~\eqref{eq:relaxation_analytical_force} therefore provides an analytical reference for the temporal decay after the ramp.

\begin{table}[h!]
    \centering
    \caption{Parameters of the relaxation benchmark.}
    \label{tab:linear_visco_sim_parameters}
    \begin{tabular}{ccccc}
        \toprule
        $z_0$ &  $\hat{=} \varepsilon_\text{nom.}$ & $t_\text{r}$ & $t_\text{end}$ & $\tau$ \\
        \midrule
        $10^{-4}$\,m & 1\,\% & 0.15\,s & 80\,s & 15\,s \\
        \bottomrule
    \end{tabular}
\end{table}

Four formulations are compared: the fully evaluated reference solution, the original semi-implicit formulation, the proposed history-aware formulation, and a temporal extension without update of history variables for demonstration. Particular attention is paid to the holding phase. Once the ramp has ended,
\begin{equation}
    \Delta\bm z = \bm 0,
\end{equation}
although the internal variable and the resulting reaction force continue to
evolve.

For the original semi-implicit formulation, the purely kinematics-based force approximation is constant as long as the coupling kinematics remain constant, which follows from Eq.~\eqref{eqn:relaxation_fails}. At the same time, the
corresponding force-related error indicator vanishes for
$\Delta\bm z=\bm 0$. Consequently, the original update criterion cannot detect the ongoing relaxation from the coupling kinematics alone.

In the proposed formulation, the temporal force term and the
history-related error indicator remain active during the holding phase. The relaxation benchmark therefore directly tests whether the additional temporal information introduced in Sect.~\ref{sec:extension} recovers the force and internal-state evolution in the absence of changing coupling kinematics.

\subsubsection*{Results}
\begin{figure}[h!]
    \centering
    \includegraphics[width=0.8\textwidth]{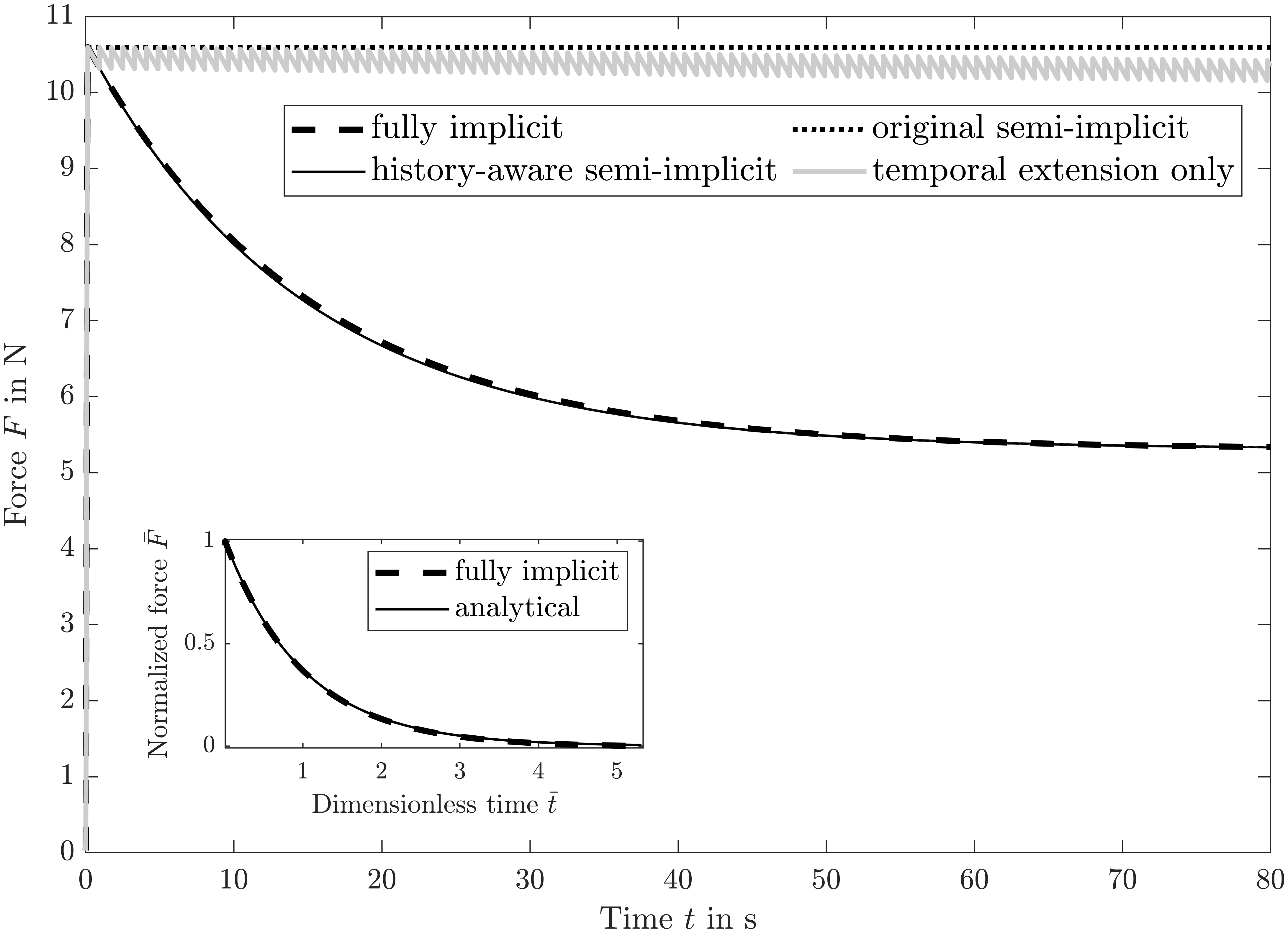}

    \caption{Force relaxation following the prescribed displacement ramp. The semi-implicit approach is compared to the history-aware semi-implicit formulation, a formulation with temporal extension only, and the fully implicit approach for reference. The inset shows the validity of the fully implicit approach using a normalization of Eq.~\eqref{eq:relaxation_analytical_force} and the dimensionless time $\bar{t}= t/\tau$.}
    \label{fig:relaxation_force}
\end{figure}

Figure~\ref{fig:relaxation_force} compares the resulting force histories. For reference, the fully implicit approach is employed. This is proven admissible by a comparison with the analytical decay in the normalized form of Eq.~\eqref{eq:relaxation_analytical_force}. The original semi-implicit approach results in a constant force, which is in line with the limitations discussed in Sect.~\ref{sec:limitations}. In contrast, the results from the history-aware extension proposed in Sect.~\ref{sec:extension} match the reference solution. Deviations result from the choice of coupling parameters, for instance tolerances, which are studied in detail in Sect.~\ref{sec:error_study}. The additional fourth curve in Fig.~\ref{fig:relaxation_force} demonstrates the necessity of the temporal propagation of history variables~(Sect.~\ref{sec:temporal_propagation}): With temporal extension of the force response and corresponding error indicator~(Sect.~\ref{sec:temporal_extension}) only, the simulation fails to replicate the reference solution, since the provided internal variables do not match the actual evolution of internal states. Thus, the output is the characteristic sawtooth function.

\begin{figure}[h!]
    \centering
    \includegraphics[width=0.8\linewidth]{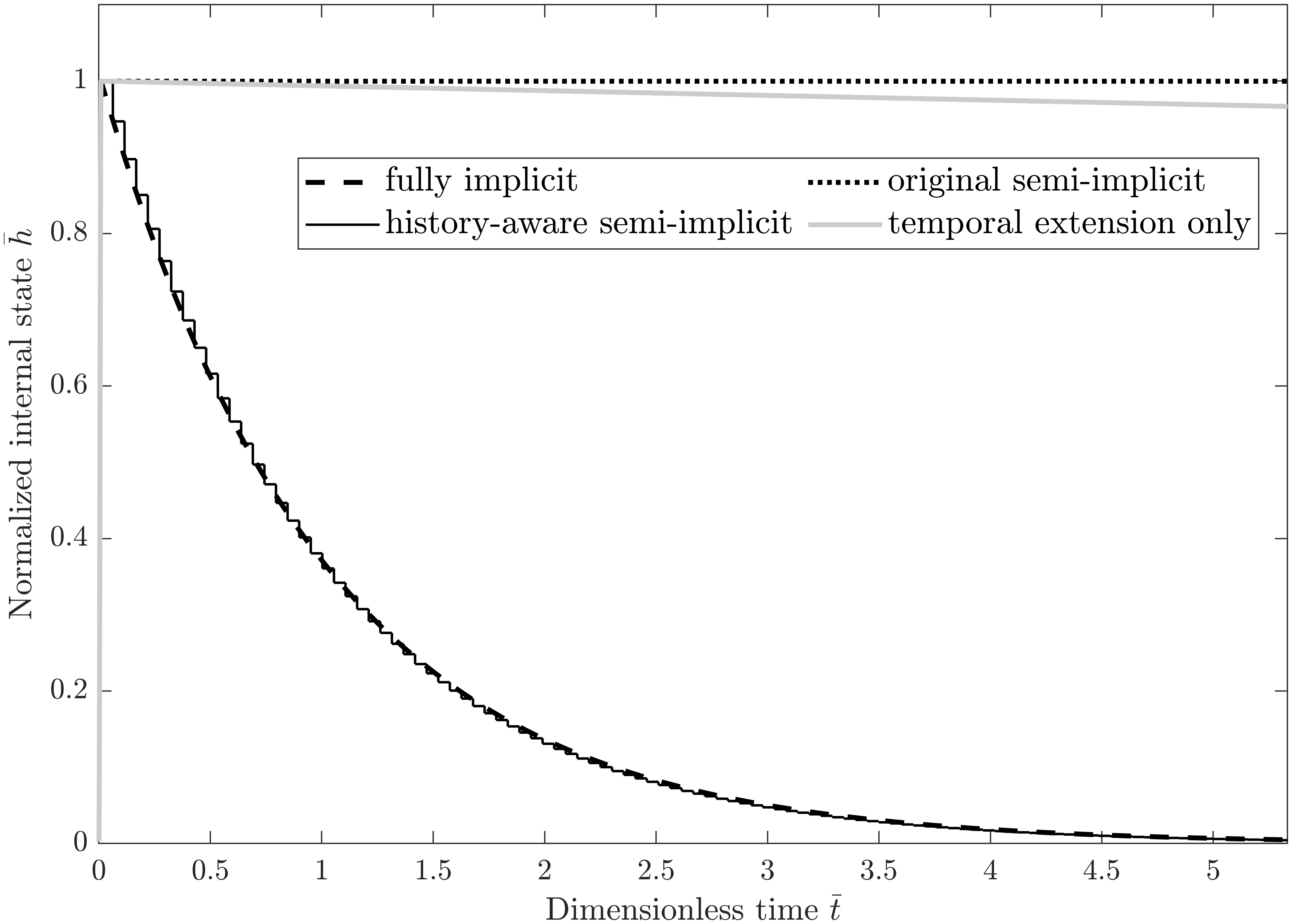}
    \caption{Evolution of the averaged internal variable~$\tilde{h}$ during the relaxation benchmark, normalized to $\text{max}(\tilde{h})$.}
    \label{fig:relaxation_history}
\end{figure}

Besides the observable force response, the evolution of internal variables is analyzed. For the single-branch model, there is only one internal variable at each integration point. However, because of multiple integration points, a spatially averaged quantity is defined for visualization
\begin{equation}
    \tilde h(t)
    =
    \frac{1}{N_h}
    \sum_{j=1}^{N_h} h_j(t).
\end{equation}
The plot in Fig.~\ref{fig:relaxation_history} illustrates the evolution of the averaged internal variable~$\tilde{h}$. First, it underlines the necessity of the temporal propagation of internal variables, hence, only the history-aware extension of the semi-implicit approach is capable of approximating the decay of the internal variable. Furthermore, it demonstrates the stepwise evolution of internal variables when approximating, which is the update of internal states only before a real FE call~(Sect.~\ref{sec:temporal_propagation}).

\subsection{Dynamic prescribed-loading benchmark}
\label{sec:dynamic_loading_benchmark}

The relaxation benchmark investigates temporal history evolution isolated from evolving coupling kinematics. In the second benchmark, the coupling kinematics and the internal material state evolve simultaneously. Hence, the single-branch model is subjected to harmonic displacement
\begin{equation}
    z(t) = A\sin(\omega t),
    \label{eqn:harmonic_displacement}
\end{equation}
where $A$ denotes the displacement amplitude and $\omega$ the excitation frequency. With the dimensionless frequency
\begin{equation}
    \Omega := \omega \tau,
\end{equation}
which relates excitation and material relaxation, three characteristic regimes are considered:
\begin{equation}
    \Omega_1 \ll 1,
    \qquad
    \Omega_2 \approx 1,
    \qquad
    \Omega_3 \gg 1 .
    \label{eq:omega_tau_regimes}
\end{equation}
The respective excitation frequencies are summarized in Tab.~\ref{tab:dynamic_loading}. For $\Omega = \Omega_1$, the excitation is slow relative to the material relaxation, so that the effect of the Maxwell branch is negligible. For $\Omega = \Omega_3$, the excitation is fast compared to the material relaxation, so that the subsystem appears stiffer. The intermediate regime $\Omega = \Omega_2$ represents comparable excitation and relaxation time scales and is therefore expected to exhibit the strongest interaction between kinematic and temporal evolution.

\begin{table}[h!]
    \centering
    \caption{Parameters of the dynamic prescribed-loading benchmark.}
    \label{tab:dynamic_loading}
    \begin{tabular}{cccccc}
        \toprule
        $A$ & $\Omega_1$ & $\Omega_2$ & $\Omega_3$ & with &$\tau$ \\
        \midrule
        $10^{-4}$\,m & 0.1 &1 & 10 && 15\,s \\
        \bottomrule
    \end{tabular}
\end{table}

The fully implicit solution and the proposed history-aware formulation are compared under otherwise identical conditions. The force response is again examined directly in the force--displacement plane. This representation provides a compact view of both the amplitude and phase relation between the prescribed motion and
the subsystem response.

\begin{figure}[h!]
    \centering
    \includegraphics[width=0.8\linewidth]{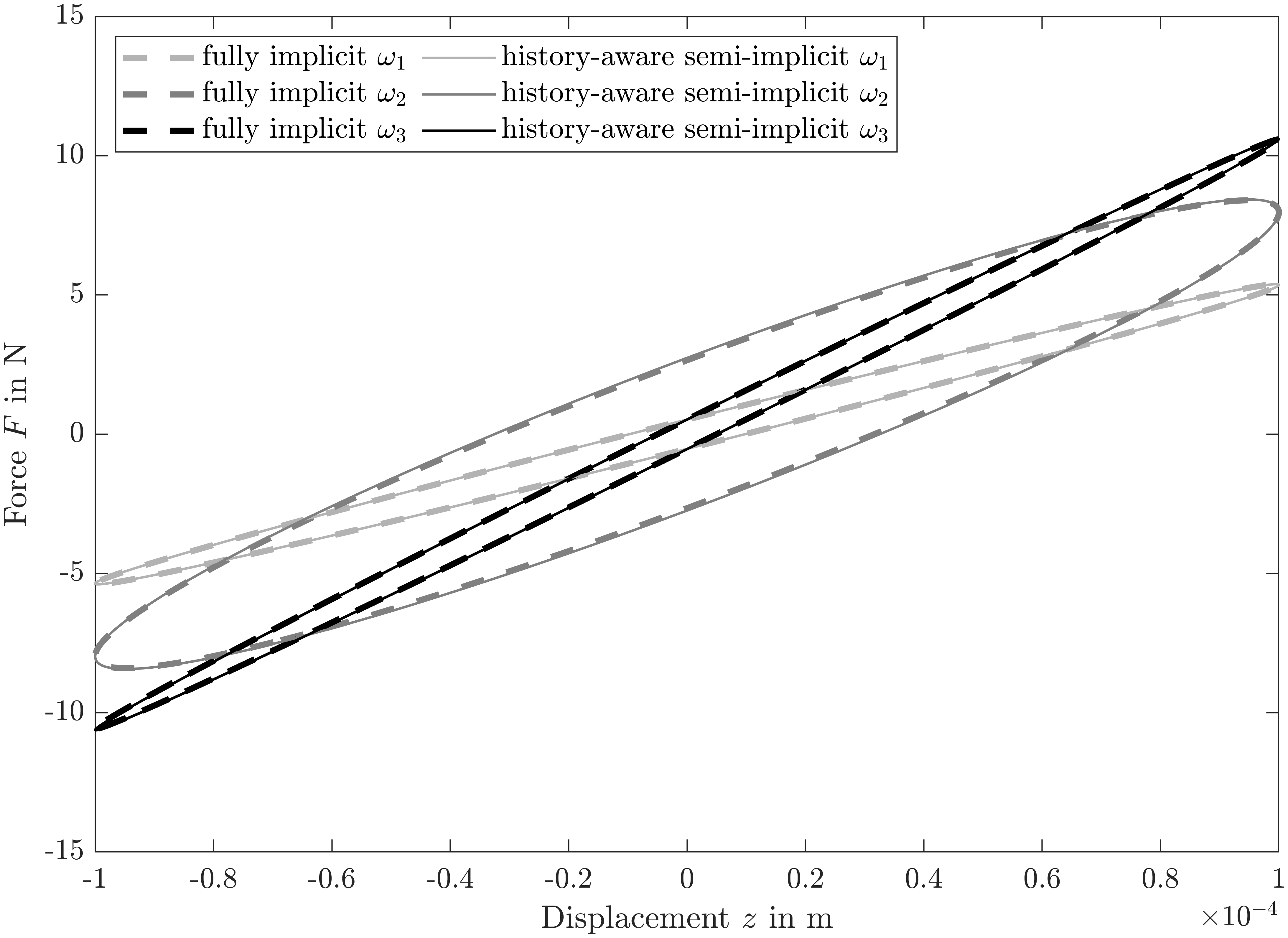}
    \caption{Force--displacement hysteresis loops for the prescribed harmonic loading. Tolerances for the semi-implicit approach are $\mathrm{TOL}_\text{f}=10^{-3}$\,N and $\mathrm{TOL}_\text{h}=10^{-3}$.}
    \label{fig:harmonic_hysteresis}
\end{figure}

\subsubsection*{Results}
Figure~\ref{fig:harmonic_hysteresis} shows the force--displacement response over the last period. The hysteresis loops are closed, indicating that the response has reached a stationary state. For all three characteristic regimes~$\Omega$, the history-aware semi-implicit solution shows good agreement with the reference solution.\\
For a quantitative comparison, relative errors of force amplitude and absolute errors of the phase are evaluated
\begin{equation}
    e_\text{A}
    =
    \frac{
        \left|
            \hat F-\hat F_\mathrm{ref}
        \right|
    }{
        \hat F_\mathrm{ref}
    },
    \qquad
        e_\mathrm{\varphi}
    =
    \left|
        \varphi_F-\varphi_{F,\mathrm{ref}}
    \right|.
    \label{eq:errors}
\end{equation}
Here, the notation refers to the harmonic response
\begin{equation}
    F(t)
    \approx
    \hat F
    \sin\left(
        \omega t+\varphi_F
    \right),
    \label{eq:harmonic_force_representation}
\end{equation}
corresponding to the harmonic displacement in Eq.~\eqref{eqn:harmonic_displacement}. The error is listed in Tab.~\ref{tab:harmonic_error}. The table underlines that for the chosen coupling parameters, including tolerances, the error is small (see also Sect.~\ref{sec:error_study}).

\begin{table}[h!]
    \centering
    \caption{Relative number of FE reference evaluations (as defined in Sect.~\ref{sec:error_study}), amplitude and phase errors of the semi-implicit formulation relative to the fully implicit reference solution corresponding to Fig.~\ref{fig:harmonic_hysteresis}, $\Diamond$ denoting \textit{below numerical resolution}.}
    \label{tab:harmonic_error}
    \setlength{\tabcolsep}{15pt}
    \begin{tabular}{ccccc}
        \toprule
          & unit & $\Omega_1$ & $\Omega_2$ & $\Omega_3$  \\
          \midrule
          $N_\text{FE}/N_\text{FE}^\text{full}$ & - &  $1.09 \cdot 10^{-1}$ &  $2.99 \cdot 10^{-2}$ &  $3.10 \cdot 10^{-2}$\\
        \midrule
        $e_A$ & - & $1.4 \cdot 10^{-4}$ & $3.7 \cdot 10^{-3}$ &  $3.6\cdot 10^{-3}$ \\
        \midrule
        $e_\varphi$ & rad & $\Diamond$ & $6.7 \cdot 10^{-3}$ & $\Diamond$  \\
        \bottomrule
    \end{tabular}
\end{table}

The accuracy of the local history approximation depends not only on the excitation frequency but also on the time elapsed since the last complete subsystem evaluation and consequently on the coupling conditions, which is further analyzed in Sect.~\ref{sec:error_study}. 

An illustration of the internal state evolving during the harmonic benchmark simulation is given in Appendix~\ref{appendix}.

\subsection{Coupled dynamic benchmark}
\label{sec:coupled_dynamic_benchmark}

The preceding prescribed-loading benchmark evaluates the coupling approximation under dynamic loading while the interface motion is imposed independently of the subsystem response. In the present benchmark, the interface coordinate is instead obtained from the equations of motion. Consequently, deviations in the approximated subsystem force directly affect the subsequent system trajectory and thereby also the future loading of the FE subsystem.

A single-degree-of-freedom oscillator is considered, in which the viscoelastic FE subsystem provides the restoring and dissipative force,
\begin{equation}
    m\ddot z + F_{\mathrm{FE}}(z,\bm h)=0 .
    \label{eq:coupled_sdof}
\end{equation}
The system is released from the undeformed configuration with an initial velocity,
\begin{equation}
    z(0)=0,
    \qquad
    \dot z(0)=v_0,
    \label{eq:coupled_initial_conditions}
\end{equation}
and subsequently undergoes free vibration without external excitation.

In contrast to the single-branch material model employed in the preceding controlled benchmarks, the complete generalized Maxwell model is used here. The FE subsystem therefore contains several internal relaxation processes acting on different time scales. This provides a more representative test of the proposed coupling strategy while retaining a linear material response for which the fully implicit solution can serve as a well-defined numerical reference. Again, both the simulations with history-aware and fully implicit coupling employ identical loading, material and integration parameters.

\subsubsection*{Results}

\begin{figure}[htbp]
    \centering
    \subfloat[Force]{\includegraphics[width=0.47\linewidth]{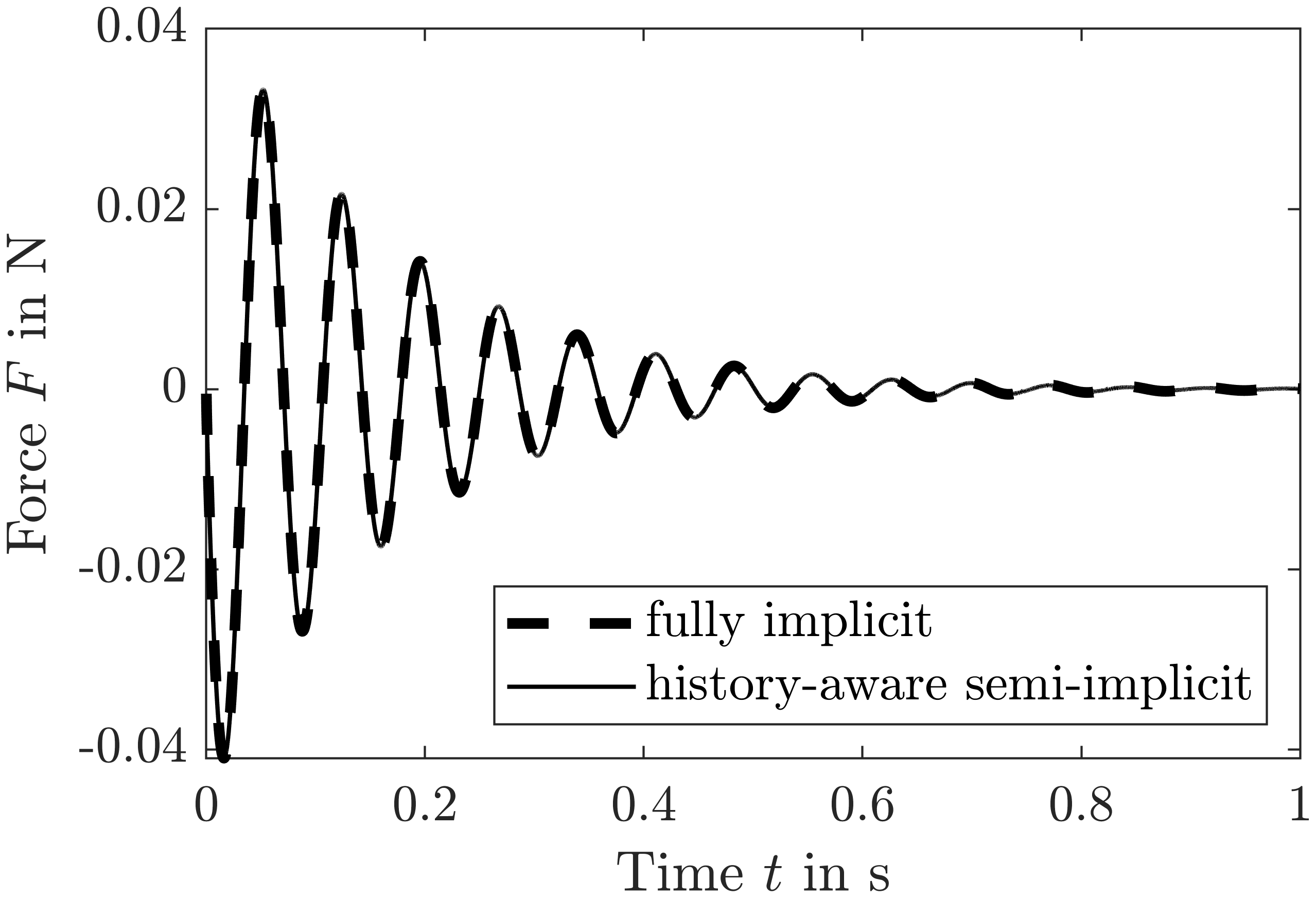}\label{fig:coupled_dynamic_response_force}}
    \hfill
    \subfloat[Displacement]{\includegraphics[width=0.47\linewidth]{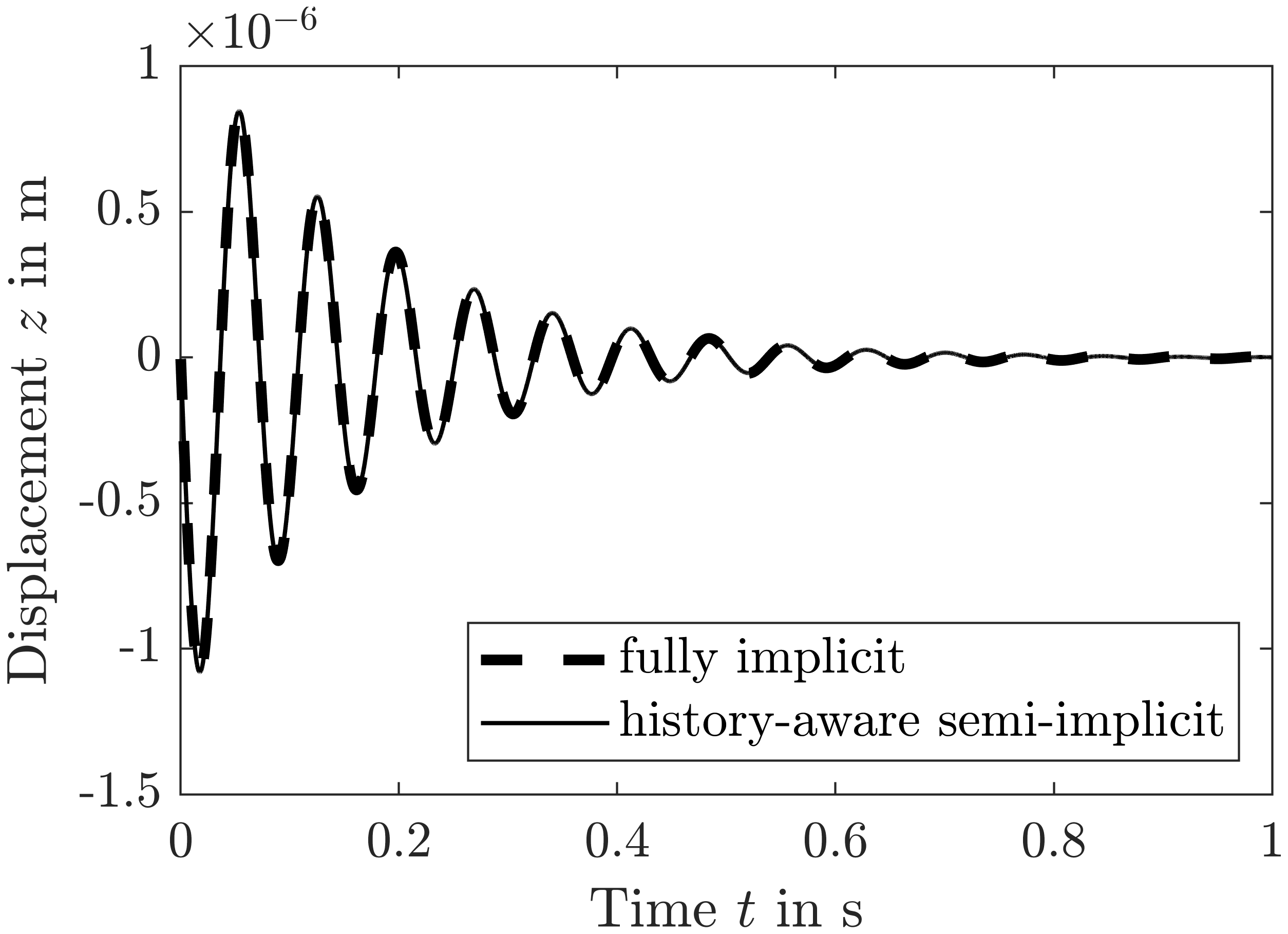}\label{fig:coupled_dynamic_response_disp}}
    \caption{Free-vibration of the coupled single-degree-of-freedom system obtained with the fully implicit and history-aware semi-implicit coupling formulations for $m= 5$\,kg and $v_0=10^{-4}$\,m/s.}
    \label{fig:coupled_dynamic_response}
\end{figure}

Figure~\ref{fig:coupled_dynamic_response} compares the fully implicit reference solution with the history-aware semi-implicit formulation for the freely decaying response of the coupled system. The tolerances for the semi-implicit coupling are chosen such that the local approximation is retained in approximately \(92\,\%\) of the update decisions. This comparatively high reuse rate provides a demanding test of whether the accumulated approximation error affects the coupled system trajectory. Agreement of the semi-implicit and fully implicit trajectories thus verifies that the proposed history-aware approximation remains sufficiently accurate when the subsystem response is embedded in a dynamically coupled feedback loop.

The subsystem forces in Fig.~\ref{fig:coupled_dynamic_response_force} show that the semi-implicit formulation reproduces both the oscillation frequency and the decay of the fully implicit reference. Since the interface motion is determined dynamically rather than prescribed, deviations in the approximated FE force would directly alter the subsequent system trajectory. Agreement of the force histories indicates that the local approximation captures the viscoelastic restoring and dissipative response sufficiently accurately despite the simultaneous contribution of multiple Maxwell branches. 

The corresponding displacement histories are shown in Fig.~\ref{fig:coupled_dynamic_response_disp}. The close agreement therefore confirms that the history-aware approximation remains consistent under dynamic feedback. The maximum absolute deviations from the fully implicit reference solution, normalized by the respective maximum absolute reference values, amount to \(0.28\,\%\) for the displacement and \(0.43\,\%\) for the reaction force. The influence of the error tolerances on the number of full subsystem evaluations and on the resulting approximation error is investigated separately in Sect.~\ref{sec:error_study}.

\subsection{Assessment of error indicators and update control}
\label{sec:error_study}

The preceding benchmarks demonstrate that the proposed history-aware formulation can reproduce both prescribed and dynamically coupled responses. The remaining question is whether the error indicators introduced in Sect.~\ref{sec:error_estimation} provide a suitable basis for controlling the reuse of the local subsystem approximation and how the resulting update strategy affects the computational effort. The present section therefore assesses the force- and history-related error estimates and subsequently investigates the accuracy--efficiency trade-off obtained by varying the history tolerance.

\subsubsection*{Assessment of the error indicators}
\label{sec:error_indicator_assessment}

The reliability of the proposed update criteria is examined using the prescribed harmonic excitation introduced in Sect.~\ref{sec:dynamic_loading_benchmark}. The estimated force and history errors are compared with their actual deviations, evaluated by additional diagnostic FE calculations. These evaluations do not affect the semi-implicit coupling procedure or its update decisions.

\begin{figure}[htbp]
    \centering
    \subfloat[Complete excitation cycle]{\includegraphics[width=0.47\linewidth]{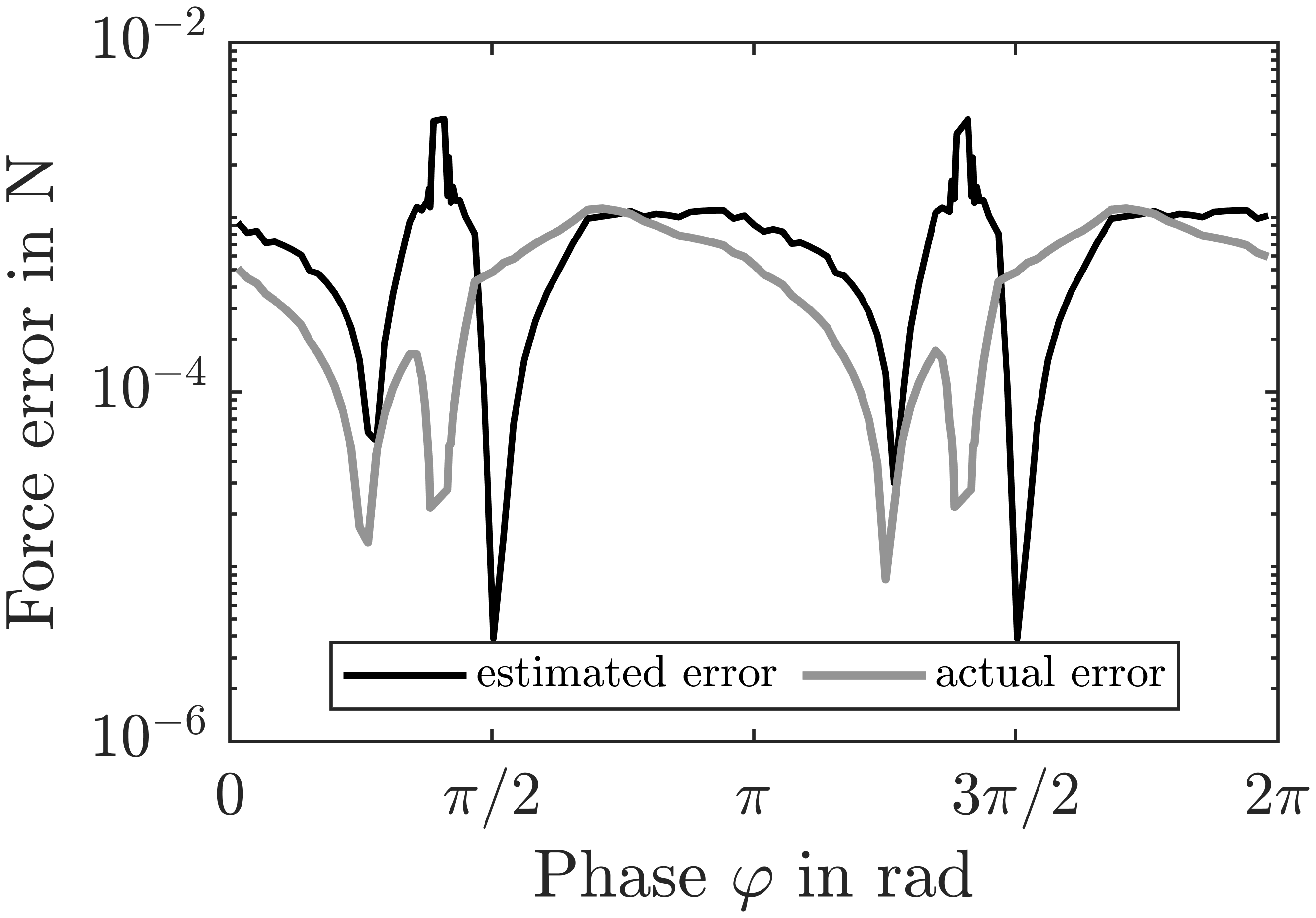}\label{fig:force_error}}
    \hfill
    \subfloat[Detailed intervals of successive reference evaluations]{\includegraphics[width=0.47\linewidth]{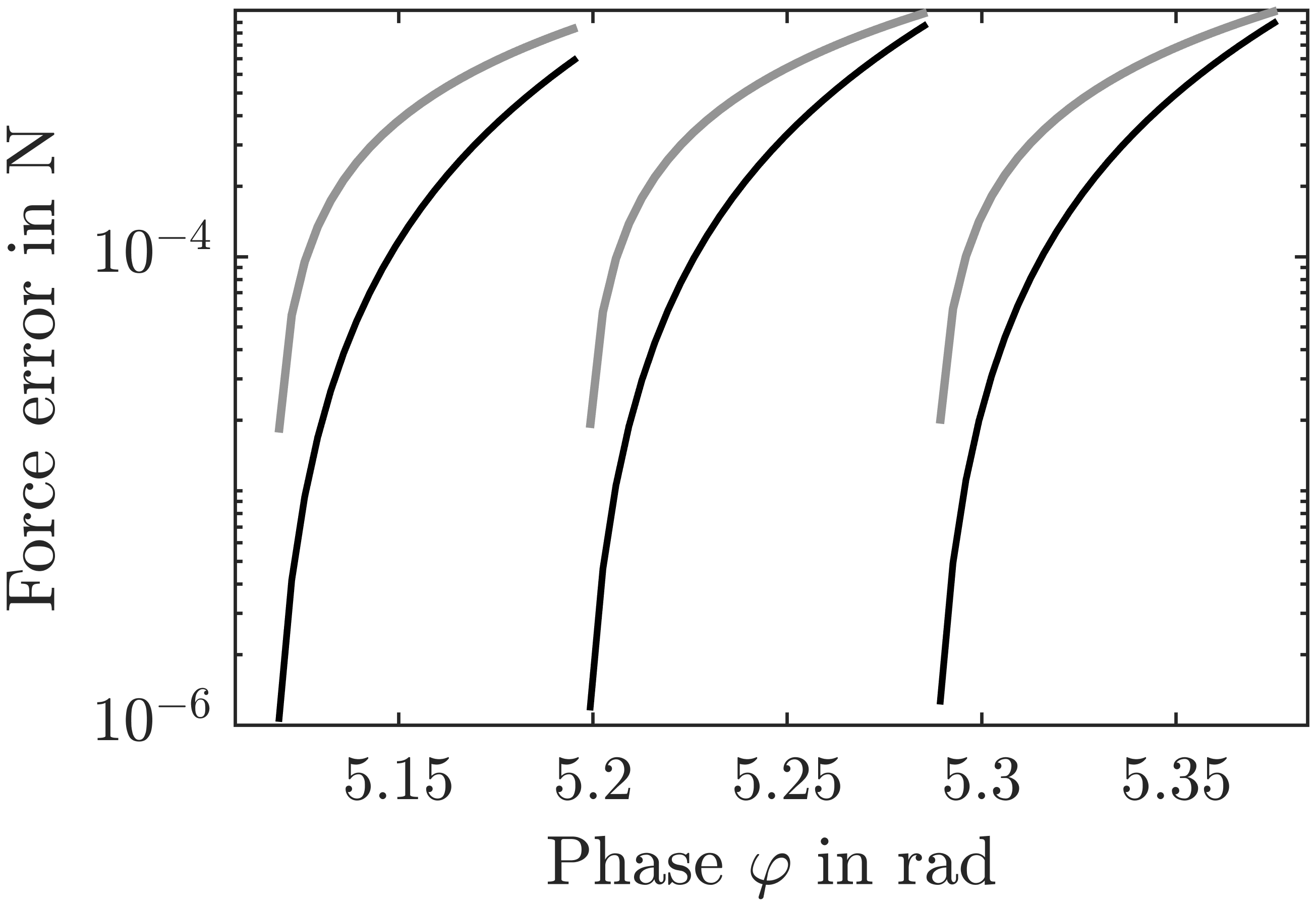}\label{fig:force_error_detail}}
    \caption{Estimated and actual local force errors during prescribed harmonic loading.}
    \label{fig:force_error_indicator}
\end{figure}

\begin{figure}[htbp]
    \centering
    \subfloat[Complete excitation cycle]{\includegraphics[width=0.47\linewidth]{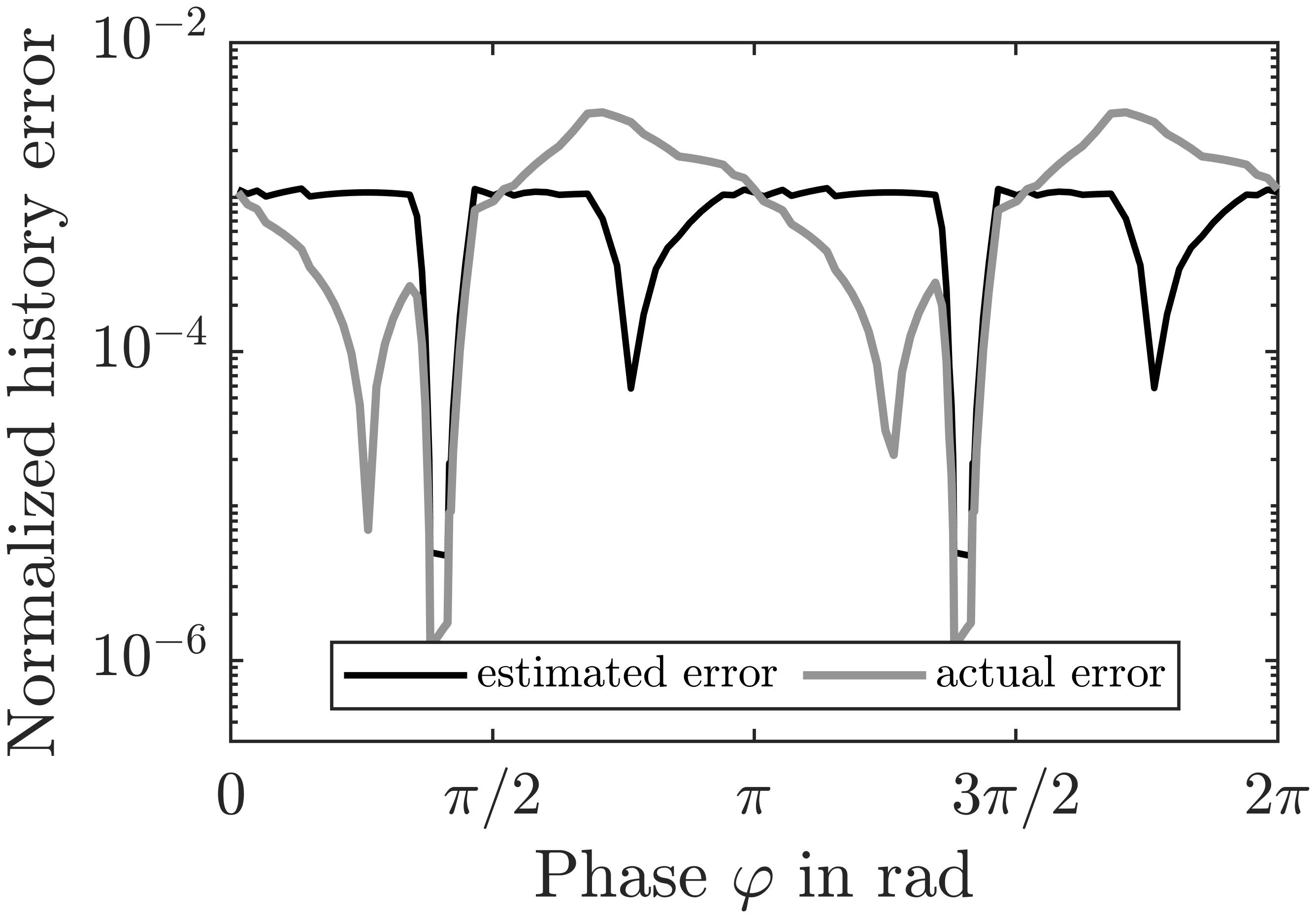}\label{fig:history_error}}
    \hfill
    \subfloat[Detailed intervals of successive reference evaluations]{\includegraphics[width=0.47\linewidth]{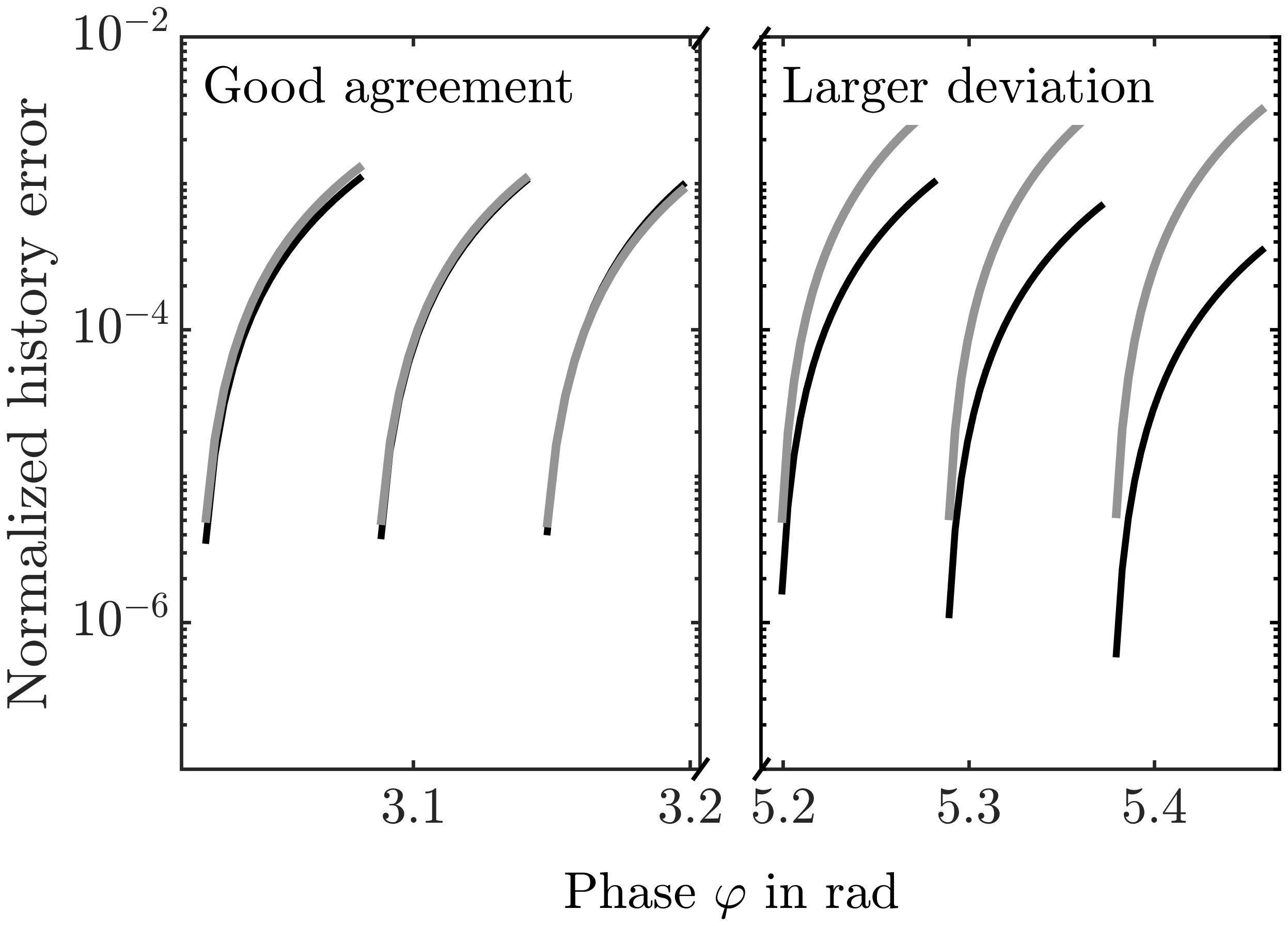}\label{fig:history_error_detail}}
    \caption{Estimated and actual local history errors during prescribed harmonic loading.}
    \label{fig:history_error_indicator}
\end{figure}

Figure~\ref{fig:force_error_indicator} compares the estimated and
actual force errors. The indicator generally captures the
increase in approximation error between successive FE
reference updates, although quantitative deviations and
occasional underestimations occur.

The history-error comparison in
Fig.~\ref{fig:history_error_indicator} shows that the simplified indicator captures the qualitative evolution of the actual history approximation error well. Similar to the force-error indicator, the estimated error generally follows the growth of the actual error between successive FE reference evaluations. However, discrepancies in magnitude occur, particularly regarding the maximum error reached directly before a reference update. For the history indicator, these differences may partly be attributed to the neglected mixed temporal--kinematic derivatives. The simplified formulation is retained to avoid additional FE evaluations, as the indicator is primarily intended to guide adaptive reference updates rather than to provide a rigorous upper bound on the approximation error.

\subsubsection*{Computational efficiency and update control}
\label{sec:update_control}

\begin{figure}[htbp]
    \centering
    \subfloat[Accuracy--effort relationship for the relaxation
test at six history tolerances.]{\includegraphics[width=0.47\linewidth]{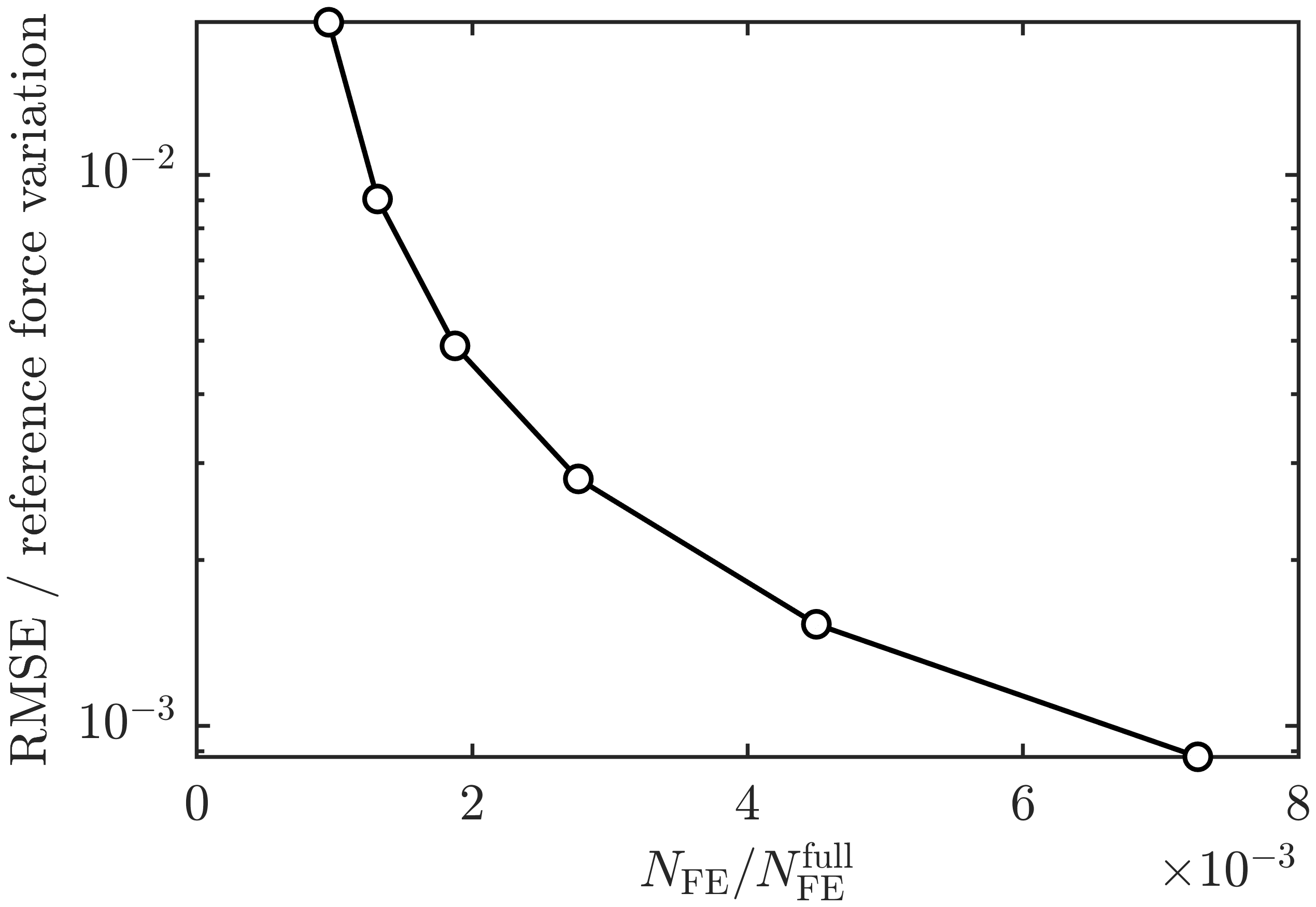}\label{fig:accuracy_vs_FE_calls}}
    \hfill
    \subfloat[Number of triggered update criteria during the
relaxation test as a function of the history tolerance.]{\includegraphics[width=0.47\linewidth]{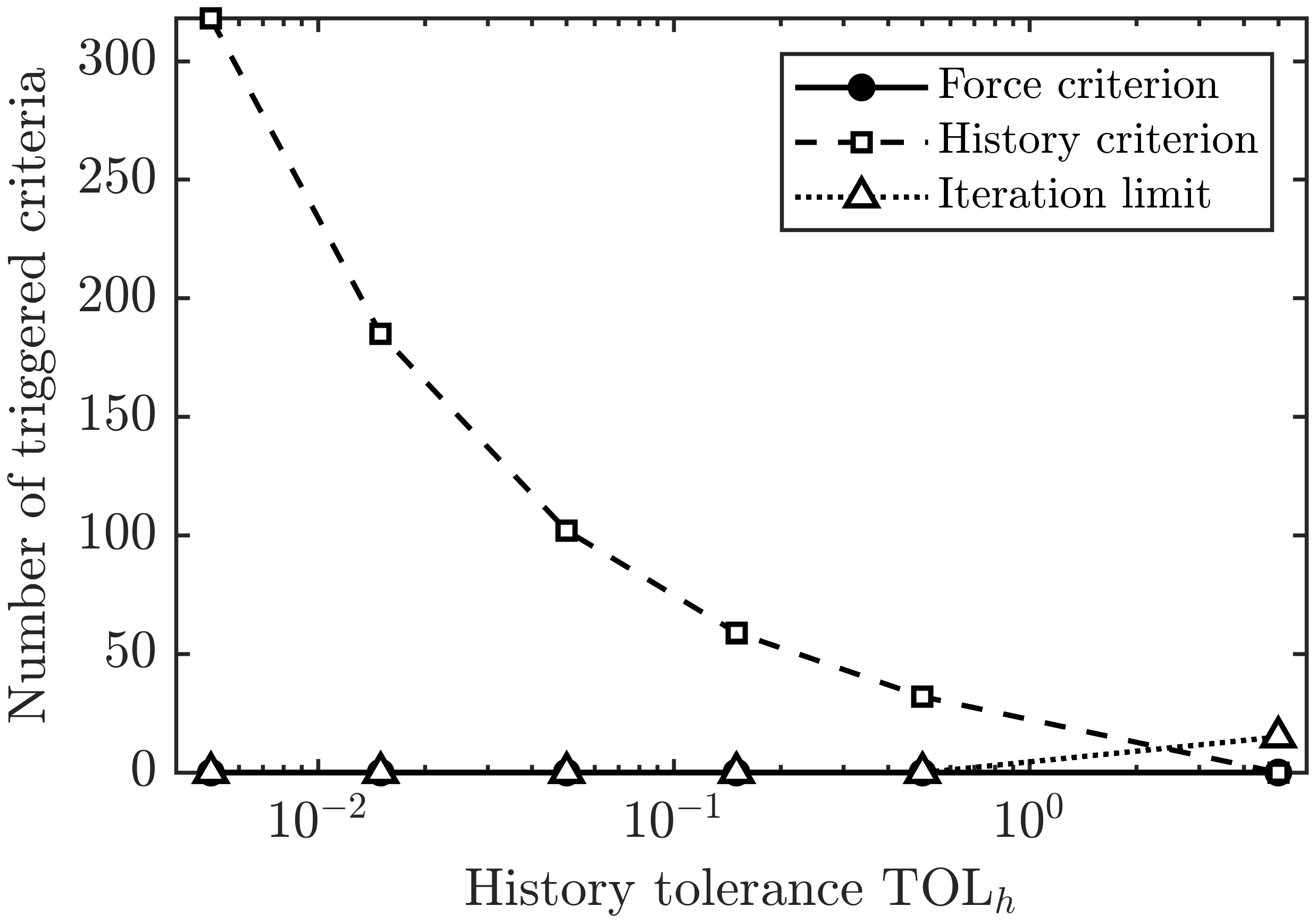}\label{fig:update_reasons}}
    \caption{Investigation of the history tolerance parameter.}
\end{figure}

The influence of the history-related tolerance on the accuracy and update frequency is investigated using the relaxation test introduced in Sect.~\ref{sec:relaxation_benchmark}. Six values of $\mathrm{TOL}_\text{h}$
are considered (see Fig.~\ref{fig:update_reasons}) while keeping the force-related tolerance and all remaining numerical parameters unchanged. The resulting force responses are compared with a fully implicit reference solution.

To quantify the reduction in FE evaluations, the number of full FE reference evaluations $N_\mathrm{FE}$ performed at accepted time steps in the history-aware semi-implicit coupling is related to the total number of FE evaluations $N_\mathrm{FE}^\mathrm{full}$ performed in the fully implicit approach, including evaluations during the internal iterations of the MBS time integrator. Additional perturbation evaluations, diagnostic FE evaluations, and internal solver evaluations during the semi-implicit initialization phase are not included in $N_\mathrm{FE}$. The ratio $N_\mathrm{FE}/N_\mathrm{FE}^\mathrm{full}$ thus accounts for both the reuse of the local approximation across successive time steps and the avoidance of FE evaluations during corrector iterations. It does not represent the total computational effort, which is also discussed in Sect.~\ref{sec:sirm_computational_cost}.

Figure~\ref{fig:accuracy_vs_FE_calls} illustrates the relationship between this ratio and the approximation accuracy. The force error is expressed as the root-mean-square deviation normalized by the force variation of the reference solution. Increasing $\mathrm{TOL}_\text{h}$ reduces the normalized number of FE reference evaluations, $N_\mathrm{FE}/N_\mathrm{FE}^\mathrm{full}$,  from approximately $7.3\times10^{-3}$ to $1.0\times10^{-3}$,  while the normalized RMS force error increases from about $0.09\,\%$ to $1.9\,\%$. This demonstrates a systematic trade-off between the permitted history approximation error and the required number of FE evaluations.

The corresponding update statistics are shown in Fig.~\ref{fig:update_reasons}. For small history tolerances, reference updates are predominantly triggered by the history-related criterion. Its contribution decreases substantially as the tolerance is relaxed, whereas the force-related criterion remains largely inactive. At the largest tolerance, the maximum number of consecutive accepted time steps without a reference update becomes the limiting factor.

These results highlight the importance of a separate history-related update criterion. The proposed update control captures the impact of evolving internal variables and allows the frequency of FE reference evaluations to be adjusted through the history tolerance.

\section{Application to a Nonlinear History-Dependent Black-Box Model}
\label{sec:sirm}

\subsection{Nonlinear black-box model}\label{sec:nonlinear_black_box}
The presented framework is not limited to linear systems, which could also be included more efficiently into MBS, but can be applied to nonlinear subsystems. A nonlinear history-dependent material model is the \textit{Stress-Induced Restructuration Model}~(SIRM)~\cite{Plagge_2017,Plagge_2020}, so that a nonlinear FE analysis with the SIRM represents a nonlinear subsystem. The black-box approach is retained, only the number of internal variables changes. Initial investigations on the integration of the SIRM into multibody simulations were presented in~\cite{Niemeyer2026}.

In the case of the chosen version of SIRM, $n_\text{STATV} =20$ internal variables at each integration point are required. Since the SIRM is a physically motivated model, the variables describe the evolution of the microstructure under macroscopic loading, for instance, changes in the filler network. However, the meaning of the individual entries is irrelevant for the coupling framework.

The nonlinearity becomes evident in the FE subsystem itself and does not affect the coupling framework or the time integration of MBS. Regarding computational time, nonlinear FE calls are in general more expensive due to iterative solving. Efficiency enhancements therefore also play a role within the FE subsystems, which is not part of this contribution. 

The previously presented history-aware extension requires the black box to deliver the approximated derivatives via finite differences. The temporal probe remains unchanged. However, the constitutive time integration of the SIRM requires a nonzero time increment. Therefore, the kinematic perturbation is evaluated over the same time increment and from the same preceding material state as the reference evaluation. The kinematic perturbation call yielding $(\bm{f}_\ell^{\delta z_j},\bm{h}_\ell^{\delta z_j})$ is computed based on the black box call
\begin{equation}
    \mathcal{B} \left(\bm{z}_\ell +\delta z_j\bm e_j , \bm{h}_{\ell^-},t_\ell  \right).
\end{equation}

\begin{figure}[h!]
\centering
\begin{tikzpicture}[
    line join=round,
    x={(1.1329cm,-0.1979cm)}, y={(0.5283cm,0.4244cm)}, z={(0cm,1.1590cm)},
    edge/.style={draw=black!80, line width=0.5pt},
    meshside/.style={draw=black!40, line width=0.3pt},
    meshtop/.style={draw=black!80, line width=0.3pt},
]
  \def\cylH{2.4}      
  \def\nAx{5}         
  \def\sqW{0.42}      
  \def\tRing{0.5}     
  \def\phiL{205}      
  \def\phiR{385}
  \colorlet{gammac}{black!55}

  \shade[left color=black!20, middle color=black!6, right color=black!28]
    plot[domain=\phiL:\phiR, samples=72] ({cos(\x)},{sin(\x)},0)
    -- plot[domain=\phiR:\phiL, samples=72] ({cos(\x)},{sin(\x)},\cylH) -- cycle;

  \foreach \k in {10,...,17}
    \draw[meshside] ({cos(\k*22.5)},{sin(\k*22.5)},0)
                 -- ({cos(\k*22.5)},{sin(\k*22.5)},\cylH);
  \foreach \j in {1,...,4}
    \draw[meshside] plot[domain=\phiL:\phiR, samples=72]
      ({cos(\x)},{sin(\x)},{\j*\cylH/\nAx});

  \fill[gammac] plot[domain=0:360, samples=120] ({cos(\x)},{sin(\x)},\cylH) -- cycle;

  \draw[meshtop] (-\sqW,-\sqW,\cylH) -- (\sqW,-\sqW,\cylH) -- (\sqW,\sqW,\cylH)
                 -- (-\sqW,\sqW,\cylH) -- cycle;
  \foreach \v in {-0.5,0,0.5} {
    \draw[meshtop] ({\v*\sqW},-\sqW,\cylH) -- ({\v*\sqW},\sqW,\cylH);
    \draw[meshtop] (-\sqW,{\v*\sqW},\cylH) -- (\sqW,{\v*\sqW},\cylH);
  }
  \foreach \m in {0,...,3}
    \foreach \i in {-2,...,1} {
      \pgfmathsetmacro\rotA{\m*90}
      \pgfmathsetmacro\phiK{\m*90+\i*22.5}
      \pgfmathsetmacro\phiKn{\m*90+(\i+1)*22.5}
      \pgfmathsetmacro\blkX{\sqW*cos(\rotA)-\sqW*\i/2*sin(\rotA)}
      \pgfmathsetmacro\blkY{\sqW*sin(\rotA)+\sqW*\i/2*cos(\rotA)}
      \pgfmathsetmacro\blkXn{\sqW*cos(\rotA)-\sqW*(\i+1)/2*sin(\rotA)}
      \pgfmathsetmacro\blkYn{\sqW*sin(\rotA)+\sqW*(\i+1)/2*cos(\rotA)}
      \draw[meshtop] (\blkX,\blkY,\cylH) -- ({cos(\phiK)},{sin(\phiK)},\cylH);
      \draw[meshtop]
        ({(1-\tRing)*\blkX+\tRing*cos(\phiK)},{(1-\tRing)*\blkY+\tRing*sin(\phiK)},\cylH)
     -- ({(1-\tRing)*\blkXn+\tRing*cos(\phiKn)},{(1-\tRing)*\blkYn+\tRing*sin(\phiKn)},\cylH);
    }

  \draw[edge] plot[domain=0:360, samples=120] ({cos(\x)},{sin(\x)},\cylH) -- cycle;
  \draw[edge] plot[domain=\phiL:\phiR, samples=72] ({cos(\x)},{sin(\x)},0);
  \draw[edge] ({cos(\phiL)},{sin(\phiL)},0) -- ({cos(\phiL)},{sin(\phiL)},\cylH);
  \draw[edge] ({cos(\phiR)},{sin(\phiR)},0) -- ({cos(\phiR)},{sin(\phiR)},\cylH);

  \foreach \xx in {-1.15,-0.95,...,1.2}
    \draw[black!60, line width=0.35pt]
      (\xx cm,{-0.4683*sqrt(1-(\xx/1.25)^2)*1cm}) -- ++(-0.15cm,-0.15cm);
  \node[anchor=north west, inner sep=1pt] at (1.2cm,-0.2cm) {$\Gamma_0$};

  \node[anchor=south east, inner sep=1pt]
    at ($({cos(\phiL)},{sin(\phiL)},\cylH)+(0.3cm,0.27cm)$) {$\Gamma_\mathrm{c}$};

  \draw[black!80, line width=0.4pt, |<->|, >=latex]
    ($({cos(\phiL)},{sin(\phiL)},0)+(-0.35cm,0)$) -- node[left] {$H$}
    ($({cos(\phiL)},{sin(\phiL)},\cylH)+(-0.35cm,0)$);
  \draw[black!80, line width=0.4pt, |<->|, >=latex]
    (-1.25cm,-0.95cm) -- node[below] {$D$} (1.25cm,-0.95cm);

  \draw[->, >=latex, line width=0.6pt] (0,0,\cylH) -- ++(0cm,0.85cm)
    node[right=1pt, pos=0.8] {$u_3 = z$};

  \begin{scope}[shift={(-2.75cm,-0.2cm)}, ->, >=latex, line width=0.45pt]
    \draw (0,0,0) -- (0.5,0,0)  node[right, inner sep=1pt] {$x_1$};
    \draw (0,0,0) -- (0,0.6,0)  node[above right, inner sep=0pt] {$x_2$};
    \draw (0,0,0) -- (0,0,0.45) node[above, inner sep=1pt] {$x_3$};
  \end{scope}
\end{tikzpicture}
\caption{Geometry for simulations run in Sect.~\ref{sec:sirm}. The displacement is defined on the top surface~$\Gamma_\mathrm{c}$, whereas the base~$\Gamma_0$ is fixed.}
\label{fig:cylinder}
\end{figure}
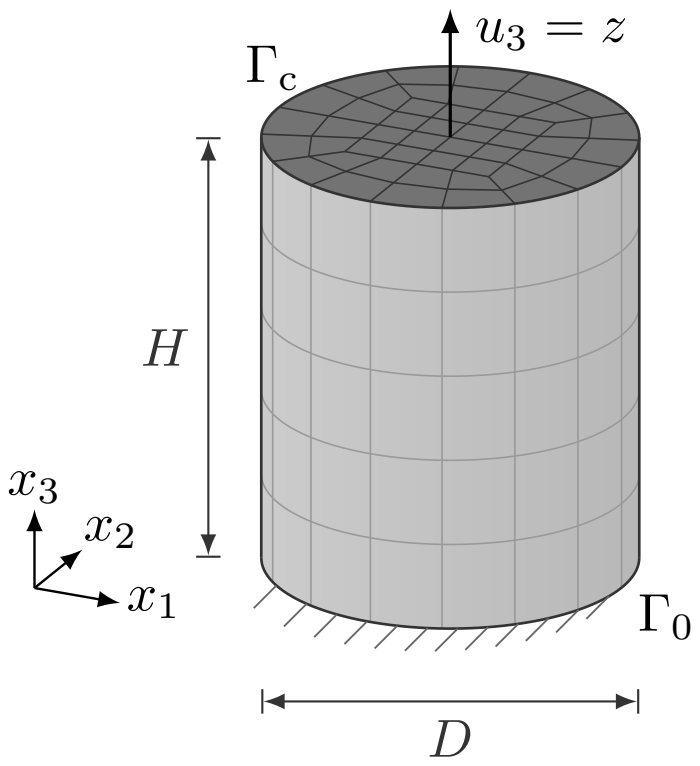
The resulting sensitivities may thus depend on the constitutive time increment used for their evaluation.

In contrast to Sect.~\ref{sec:linear_viscoelastic}, where a single-element model is employed, a cylindrical specimen discretized by multiple finite elements is considered here (see Fig.~\ref{fig:cylinder}). The full-cylinder geometry also permits multiaxial loading, which will be investigated in future studies. The geometric and discretization parameters are
summarized in Table~\ref{tab:sirm_fe_model} in Appendix~\ref{appendix}.

\subsection{Nonlinear relaxation and cyclic loading}

The applicability of the history-aware semi-implicit coupling to the nonlinear FE subsystem is investigated using relaxation and harmonic loading. Both tests employ the cylindrical geometry and the SIRM described in the preceding section. The semi-implicit results are compared with fully implicit reference solutions. The investigations focus on the accuracy of the resulting force response rather than on a detailed characterization of the constitutive material model.

\begin{figure}[h!]
    \centering
    \includegraphics[width=0.6\linewidth]{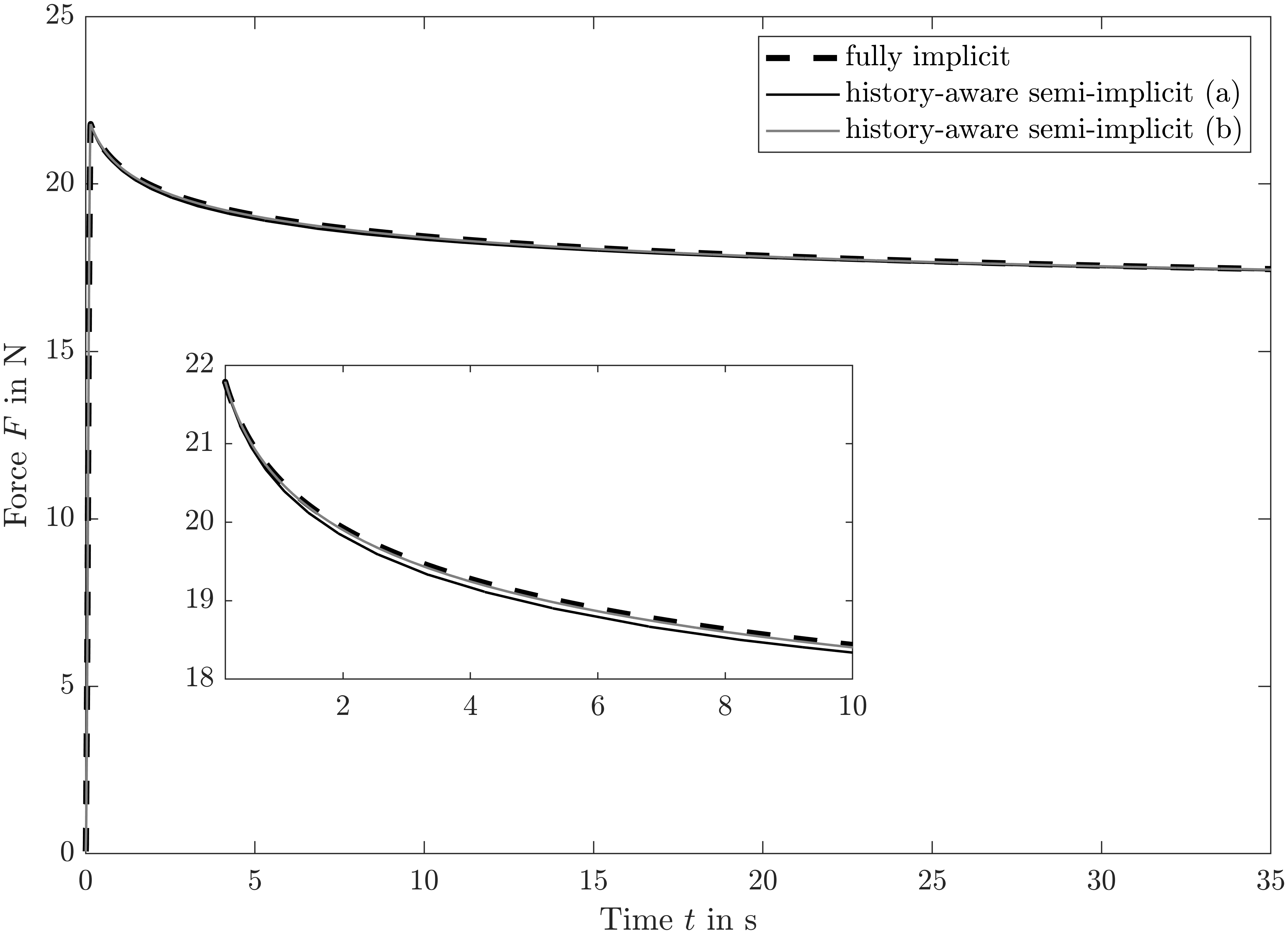}
    \caption{Force relaxation of the nonlinear SIRM cylinder
    compared with the fully implicit reference solution.
    Two history tolerances are considered, with
    $\mathrm{TOL}_{\text{h,b}}=0.1\,\mathrm{TOL}_{\text{h,a}}$.
    The inset shows the initial relaxation response.}
    \label{fig:sirm_relaxation}
\end{figure}

For the relaxation test, an axial stretch of $\lambda=1.1$ is prescribed and subsequently held constant. Figure~\ref{fig:sirm_relaxation} compares the resulting force responses over a simulation interval of $35\,\mathrm{s}$. In addition to the fully implicit reference, two semi-implicit solutions with different history tolerances are considered. The tolerances are $\mathrm{TOL}_{h,a}=10^{-2}$ and $\mathrm{TOL}_{h,b}=10^{-3}$, while the force-related tolerance and the remaining numerical parameters are kept unchanged.

Following the prescribed deformation, the reaction force decreases continuously as the internal material state evolves. Both semi-implicit solutions reproduce the characteristic relaxation response and remain close to the fully implicit
reference throughout the investigated interval. The enlarged representation of the first 10 s reveals a small systematic underestimation of the force by the semi-implicit solutions. This behavior is consistent with the convex relaxation response, for which first-order temporal approximations underestimate the reaction force. The maximum force deviations, normalized by the maximum absolute reference force, amount to 0.55\,\% and 0.15\,\% for the two history tolerances, respectively. Reducing the history tolerance thus improves the accuracy of the approximation.

\begin{figure}[h!]
    \centering
    \includegraphics[width=0.49\linewidth]{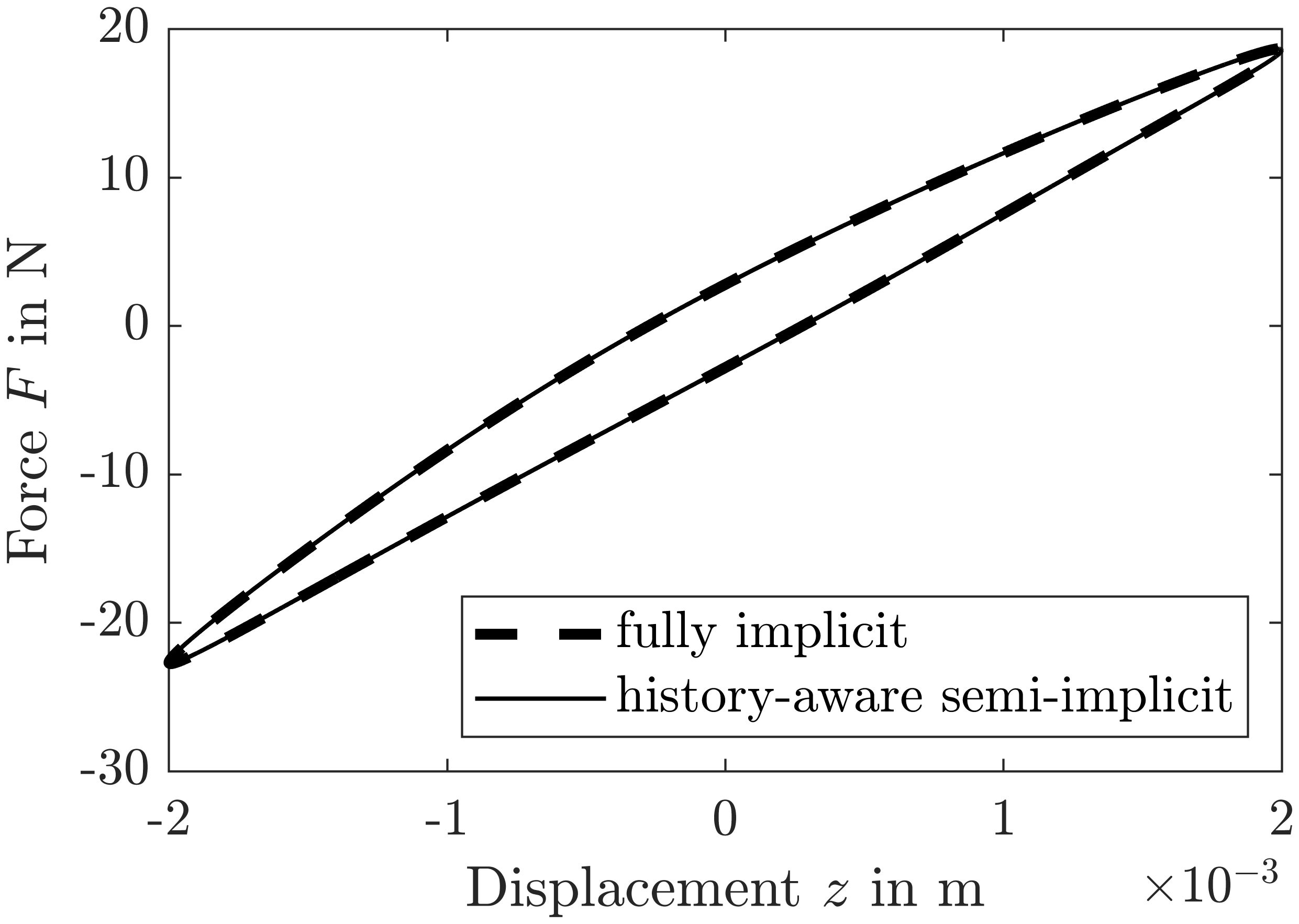}
    \caption{Force--displacement hysteresis of the nonlinear
    SIRM cylinder under prescribed harmonic axial loading.
    Comparison of the fully implicit reference and the
    history-aware semi-implicit solution.}
    \label{fig:sirm_harmonic}
\end{figure}

The second test considers harmonic axial loading with a stretch varying between $\lambda=0.9$ and $\lambda=1.1$ at an angular frequency of $\omega=0.0667\,\mathrm{rad/s}$. The resulting force--displacement response is shown in Fig.~\ref{fig:sirm_harmonic}.

The force response exhibits a pronounced hysteresis loop, with distinct loading and unloading branches. The curved branches and the asymmetric force response reflect the nonlinear and history-dependent behavior of the coupled FE subsystem. In contrast to the relaxation test, the coupling kinematics vary continuously, so that both the temporal and kinematic contributions to the local approximation become relevant.

The fully implicit and semi-implicit solutions show close agreement over the complete hysteresis loop. The maximum absolute force deviation, normalized by the maximum absolute reference force, amounts to 0.48\,\%. Hence, the proposed approximation also reproduces the cyclic response of the nonlinear subsystem without requiring a complete FE evaluation at every coupling step.

Together, both loading cases demonstrate that the history-aware semi-implicit formulation can represent the force response of a spatially resolved, nonlinear FE subsystem with evolving internal variables. The corresponding computational effort and the influence of the history tolerance are examined in the following section.

\subsection{Transferability and computational considerations}
\label{sec:sirm_computational_cost}

\subsubsection*{Transferability}

The nonlinear investigations extend the linear-viscoelastic verification to a constitutive model with a more complex dependency on deformation and loading history. In both cases, the semi-implicit coupling is based on the same approximation of the reaction forces, the temporal and kinematic propagation of the internal variables, and the combined force- and history-related update criteria. Replacing the constitutive model therefore does not require a modification of the underlying coupling formulation.

The main differences concern the internal representation of the FE subsystem and the numerical evaluation of the required sensitivities. In particular, the kinematic perturbations must be evaluated over the same time increment and from the same preceding material state as the corresponding reference solution, as described in Sect.~\ref{sec:nonlinear_black_box}. This adaptation concerns the numerical evaluation of the sensitivities rather than the structure of the local approximation or the update strategy.

\subsubsection*{Computational effort}

The computational implications for the nonlinear subsystem are assessed using the relative number of full FE reference evaluations $N_\mathrm{FE}/N_\mathrm{FE}^\mathrm{full}$ introduced in Sect.~\ref{sec:error_study},  listed in
Table~\ref{tab:sirm_fe_evaluations} for both loading cases.

\begin{table}[htbp]
    \centering
    \caption{Relative number of full FE reference evaluations
    $N_\mathrm{FE}/N_\mathrm{FE}^\mathrm{full}$
    for the nonlinear loading cases.}
    \label{tab:sirm_fe_evaluations}
    \begin{tabular}{ccc}
        \toprule
        $\mathrm{TOL}_\text{h}$ & Relaxation [\%] & Harmonic loading [\%] \\
        \midrule
        $10^{-2}$ & 0.139 & 1.50 \\
        $10^{-3}$ & 0.183 & 3.62 \\
        \bottomrule
    \end{tabular}
\end{table}

The results show that the number of required FE reference evaluations is substantially reduced. During relaxation, the relative number of FE reference
evaluations remains below 0.2\,\%, whereas approximately 1.5--3.6\,\% of the FE evaluations performed in the fully implicit approach are required under harmonic loading. Reducing the history tolerance increases the number of reference updates in both cases. The higher update frequency under harmonic loading is consistent with the continuously changing coupling kinematics, which introduce additional variations into the force response and the internal variables.

In the fully implicit coupling, repeated FE evaluations are
required during the predictor--corrector iterations of the
implicit MBS time integrator. After initialization, the
semi-implicit formulation obtains the corresponding forces
from the local approximation. Full FE reference evaluations
are then restricted to accepted coupling states at which an
update of the local approximation is required.
The avoidance of FE evaluations during the corrector
iterations is already reflected in the relative number of FE
reference evaluations listed in
Tab.~\ref{tab:sirm_fe_evaluations}.

However, the number of reference evaluations alone does not
determine the computational effort. Establishing a new linearization requires additional FE evaluations to determine the force sensitivities and the derivatives of the internal variables. In the original semi-implicit approach of Busch and  Schweizer~\cite{BuschSchweizer}, the evaluations required to construct the local approximation can be performed independently and therefore in parallel. In the present implementation, the updated internal state must first be obtained from a complete FE reference evaluation before the subsequent perturbation evaluations can be performed. Although these perturbations are independent of each other and can be executed in parallel, the resulting dependency introduces two successive evaluation stages. Assuming parallel execution of the perturbations with a computational cost comparable to a single reference evaluation, the additional effort is compensated if the existing linearization is retained for more than half of the accepted time steps. This provides a conservative estimate, since the avoidance of FE evaluations during predictor--corrector iterations further reduces the computational effort.

Further reductions in computational effort may be achieved through subsystem-specific measures, such as the reuse of suitable tangent information, improved initialization of local constitutive iterations, or parallelization within the FE subsystem. Such measures are independent of the proposed coupling formulation and are not investigated in the present work.

\section{Discussion}
\label{sec:discussion}

The investigations demonstrate that semi-implicit coupling of history-dependent subsystems requires the evolution of both the reaction forces and the internal variables to be considered. While the original kinematics-based approximation is sufficient for quasi-static subsystems, it cannot generally reproduce temporal changes at constant coupling kinematics. The proposed extension addresses this limitation, as demonstrated by the linear-viscoelastic verification and the nonlinear SIRM application. Its relevance depends on the characteristic time scales of the subsystem relative to the intervals between complete FE evaluations. For negligible changes of internal state over the reference update interval, the original approximation may remain sufficient.

The separate force- and history-related error indicators provide a means of controlling the reuse of the local approximation. The results demonstrate a trade-off between approximation accuracy and the frequency of FE reference updates. However, the estimated errors do not always coincide with the actual deviations. In particular, the neglected mixed temporal--kinematic derivatives can contribute significantly to the history approximation error. The indicators therefore serve as adaptive update criteria rather than rigorous error bounds. Furthermore, the reduced number of reference evaluations does not directly represent a computational speedup, since additional perturbation evaluations are required. Nevertheless, the elimination of complete FE evaluations during the predictor--corrector iterations offers a significant computational benefit, depending on the specific solver settings.

The proposed framework does not require access to the constitutive equations or FE matrices and is therefore largely independent of the underlying subsystem model. However, the internal variables must be accessible and restorable, and reproducible perturbation evaluations from prescribed material states must be possible. Their selection, scaling, and, where applicable, coordinate representation affect the history-related error assessment. Moreover, the first-order approximation requires sufficiently regular subsystem behavior, and the FE solver must provide stable solutions in the neighborhood of the reference state.

The present implementation is restricted to translational coupling quantities for simplicity. Rotational coupling quantities can be incorporated analogously. For rapidly evolving internal states or non-smooth constitutive responses, the validity of the local approximation may be reduced, potentially requiring more frequent reference updates or adapted perturbation strategies. When transferring the approach to other constitutive models within the FE subsystem, a model-specific adaptation of the history-related error estimation may improve its accuracy, particularly through the inclusion of selected mixed temporal--kinematic derivatives. 

Alternatively, the FE subsystem could be advanced from the last reference state using a single large integration step or intermediate substeps. The former may compromise constitutive accuracy and convergence, whereas the latter increases computational effort. Instead, the internal-state evolution is approximated locally and monitored using a dedicated error indicator.

The proposed method was deliberately investigated using comparatively simple test cases to allow a systematic verification of the individual extensions. For such small-scale FE models, the overhead associated with the coupling algorithm and the parallel execution of perturbation evaluations may constitute a considerable fraction of the total computational time. Therefore, the present investigations focus on the number of FE evaluations rather than measured execution times. Future work will address the computational performance of the proposed method for more complex, practically relevant dynamic systems.

\section{Conclusion}

The present work extends Jacobian-based semi-implicit MBS--FE coupling to history-dependent subsystems. The extension introduces a temporal force contribution, the propagation of internal variables using temporal and kinematic sensitivities, and a separate history-related error indicator. All required derivatives are obtained numerically, preserving the black-box character of the FE subsystem.

The approach is verified using generalized Maxwell models under relaxation, harmonic loading, and dynamically coupled free vibration. Its applicability to nonlinear constitutive behavior is demonstrated using a three-dimensional FE model with the SIRM. For harmonic loading of the Maxwell model, the reaction-force amplitudes differ by at most 0.37\,\% from the fully implicit reference solutions. For the nonlinear SIRM model, the number of full FE reference evaluations is reduced by more than 99\,\% during relaxation and more than 96\,\% during harmonic loading, relative to the number of FE evaluations performed in the fully implicit coupling. The history-related tolerance provides a means of controlling the trade-off between approximation accuracy and reference-update frequency.

The proposed framework thus enables semi-implicit coupling with evolving internal material states without requiring modifications to the underlying constitutive models. Its application requires access to the internal variables, reproducible subsystem evaluations, and a perturbation procedure consistent with the constitutive integration scheme. For demonstration purposes, the present numerical investigations are restricted to a single translational coupling variable, although the proposed formulation is not limited to this case.


\backmatter

\bmhead{Supplementary information}

Not applicable

\bmhead{Acknowledgements}
This contribution is part of the project ‘Integration of physically motivated material models for filled elastomers in multi-body simulations of highly dynamic systems’, which is funded by Deutsche Forschungsgemeinschaft (DFG, project number 530616502). This support is gratefully acknowledged.

\bmhead{Author contributions}
Conceptualization, Methodology, Software, Visualization, Writing -- original draft: Mascha Niemeyer. Writing -- review and editing: Laurenz Stellmach, Elmar Woschke, Daniel Juhre. Supervision, funding acquisition: Elmar Woschke, Daniel Juhre.

\bmhead{Funding information} Open Access funding enabled and organized by Project DEAL.

\bmhead{Data availability} Data will be made available upon request.

\section*{Declarations}

\bmhead{Competing interests} The authors declare no competing interests.


\noindent

\begin{appendices}

\section{}\label{appendix}

\subsection*{Integration settings and coupling parameters}

\begin{table}[htbp]
    \centering
    \small
    
    \newcommand{\tabrowstrut}{\rule[-0.4em]{0pt}{1.45em}}

    \begin{minipage}[t]{0.47\textwidth}
        \vspace{0pt}
        \centering
        \caption{Time integration settings.}
        \label{tab:integration_settings}
        \begin{tabular*}{\linewidth}{
            @{\extracolsep{\fill}}>{\tabrowstrut}lc@{}}
            \toprule
            Parameter & Value \\
            \midrule
            Abs. Tol.         & $10^{-4}$ \\
            Rel. Tol.         & $10^{-4}$ \\
            Max. step size  & $5\cdot10^{-3}$ \\
            Newton Tol.       & $10^{-4}$ \\
            Newton Max. Iter. & 4 \\
                              &   \\ 
            \bottomrule
        \end{tabular*}
    \end{minipage}
    \hfill
    \begin{minipage}[t]{0.47\textwidth}
        \vspace{0pt}
        \centering
        \caption{Default coupling parameters.}
        \label{tab:coupling_parameters}
        \begin{tabular*}{\linewidth}{
            @{\extracolsep{\fill}}>{\tabrowstrut}lc@{}}
            \toprule
            Parameter & Value \\
            \midrule
            $N_\text{init}$       & 30 \\
            $\delta_t$            & $10^{-5}$ \\
            $\delta_z$            & $10^{-6}$ \\
            $TOL_\text{f}$        & $10^{-3}$ \\
            $TOL_\text{h}$        & $5\cdot10^{-2}$ \\
            $N_\text{max. iter.}$ & 1000 \\
            \bottomrule
        \end{tabular*}
    \end{minipage}

    \par\vspace{2em}

    \begin{minipage}[t]{0.47\textwidth}
        \vspace{0pt}
        \centering
\caption{Nonlinear FE model settings.}
        \label{tab:sirm_fe_model}
        \begin{tabular*}{\linewidth}{
            @{\extracolsep{\fill}}>{\tabrowstrut}lc@{}}
            \toprule
            Parameter & Value \\
            \midrule
            Cylinder height    & 20\,mm \\
            Cylinder diameter  & 15\,mm \\
            Number of nodes    & 342 \\
            Number of elements & 240 \\
            Abs. Tol.          & $10^{-8}$ \\
            \bottomrule
        \end{tabular*}
    \end{minipage}
\end{table}

\FloatBarrier
\subsection*{Material parameters}

\begin{table}[h!]
    \centering
    \caption{General parameters of the linear-viscoelastic reference
    models. The relative branch moduli are defined as $g_i = G_i/G_0$.}
    \label{tab:linear_visco_parameters}
    \begin{tabular}{llll}
        \toprule
        Quantity & Symbol & Single-branch model & Multi-branch model \\
        \midrule
        Instantaneous shear modulus
            & $G_0$ & $3.663$\,MPa & $3.663$\,MPa \\
        Long-term shear modulus
            & $G_\infty$ & $1.832$\,MPa & $1.021$\,MPa \\
        Poisson ratio
            & $\nu$ & $0.45$ & $0.45$ \\
        Number of Maxwell branches
            & $N_\mathrm{M}$ & $1$ & $10$ \\
        Relative branch modulus
            & $g_1$ & $0.5$ & see Table~\ref{tab:prony_branches} \\
        Relaxation time
            & $\tau_1$ & $15$\,s & see Table~\ref{tab:prony_branches} \\
        \bottomrule
    \end{tabular}
\end{table}

\begin{table}[h!]
    \centering
    \caption{Prony parameters of the multi-branch linear-viscoelastic
    reference model with $g_i = G_i/G_0$.}
    \label{tab:prony_branches}
    \begin{tabular}{ccc}
        \toprule
        Branch $i$ & $g_i$ & $\tau_i$ in s \\
        \midrule
        1  & $5.595\cdot10^{-1}$ & $2.653\cdot10^{-4}$ \\
        2  & $5.839\cdot10^{-2}$ & $2.395\cdot10^{-3}$ \\
        3  & $2.835\cdot10^{-2}$ & $7.196\cdot10^{-3}$ \\
        4  & $1.539\cdot10^{-2}$ & $2.162\cdot10^{-2}$ \\
        5  & $1.480\cdot10^{-2}$ & $6.497\cdot10^{-2}$ \\
        6  & $1.441\cdot10^{-2}$ & $1.952\cdot10^{-1}$ \\
        7  & $6.981\cdot10^{-3}$ & $5.866\cdot10^{-1}$ \\
        8  & $6.800\cdot10^{-3}$ & $1.763$ \\
        9  & $8.343\cdot10^{-3}$ & $5.297$ \\
        10 & $8.332\cdot10^{-3}$ & $1.592\cdot10^{1}$ \\
        \bottomrule
    \end{tabular}
\end{table}

\FloatBarrier
\subsection*{Additional illustrations}
\begin{figure}[h!]
    \centering
    \includegraphics[width=0.6\textwidth]{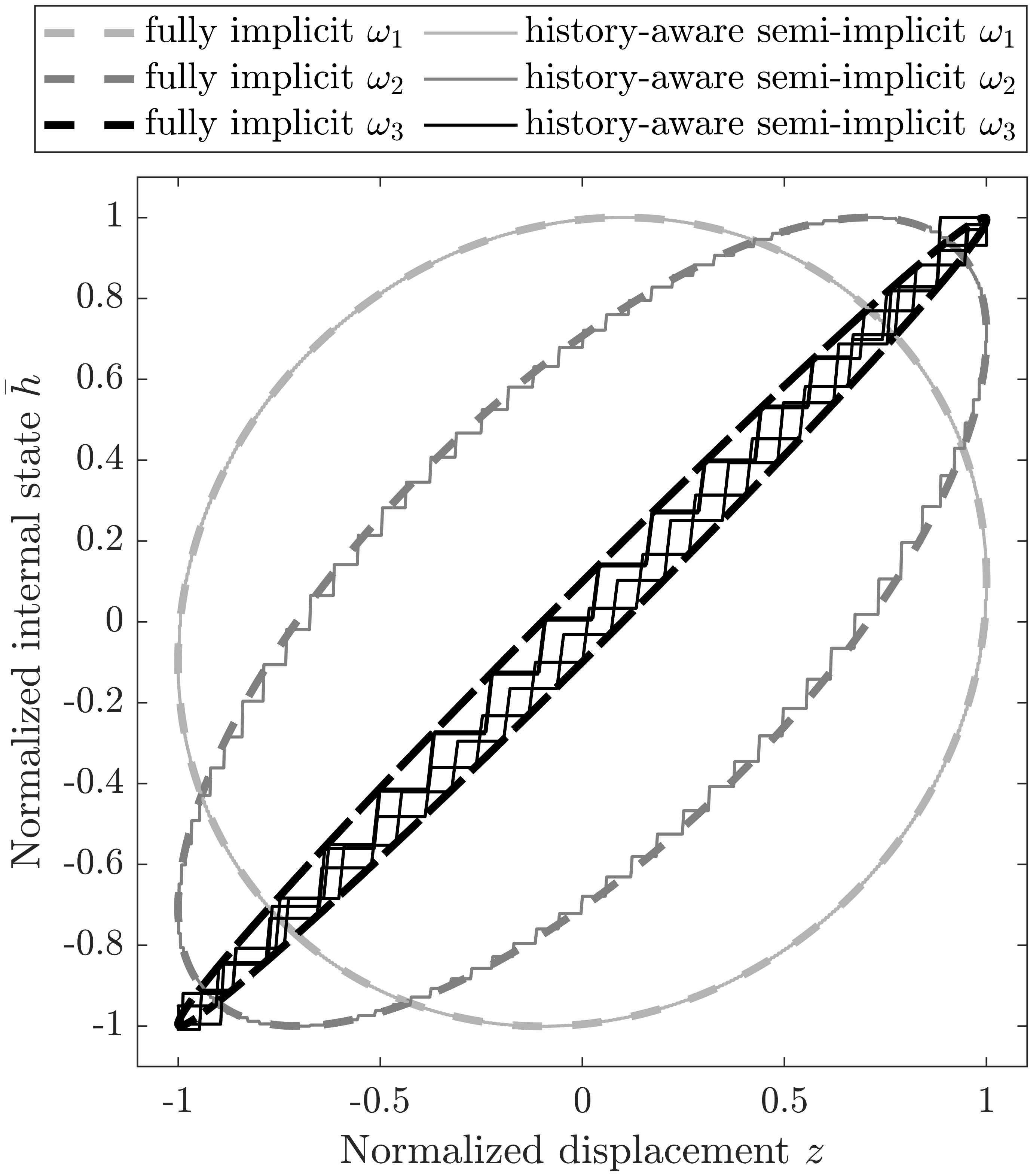}
    \caption{ Internal state evolving during prescribed harmonic displacement.}
    \label{fig:internal_state_harmonic}
\end{figure}

\end{appendices}
\FloatBarrier

\bibliography{bib}

\end{document}